\documentclass[11pt]{article}

\usepackage[margin=1.05in]{geometry}
\usepackage{amsmath,amssymb,amsthm}
\usepackage{mathtools}
\usepackage{aliascnt}
\usepackage{array,booktabs,tabularx}
\usepackage{enumitem}
\usepackage{microtype}
\usepackage{needspace}
\usepackage[hidelinks]{hyperref}
\usepackage[nameinlink,noabbrev]{cleveref}
\hypersetup{pdftitle={The Smith Random Ballot},pdfauthor={Grant Molnar}}

\theoremstyle{plain}
\newtheorem{theorem}{Theorem}[section]
\newaliascnt{proposition}{theorem}
\newtheorem{proposition}[proposition]{Proposition}
\aliascntresetthe{proposition}
\newaliascnt{lemma}{theorem}
\newtheorem{lemma}[lemma]{Lemma}
\aliascntresetthe{lemma}
\newaliascnt{corollary}{theorem}
\newtheorem{corollary}[corollary]{Corollary}
\aliascntresetthe{corollary}
\theoremstyle{definition}
\newaliascnt{definition}{theorem}
\newtheorem{definition}[definition]{Definition}
\aliascntresetthe{definition}
\newaliascnt{example}{theorem}
\newtheorem{example}[example]{Example}
\aliascntresetthe{example}

\crefname{subsection}{subsection}{subsections}
\Crefname{subsection}{Subsection}{Subsections}
\crefname{appendix}{appendix}{appendices}
\Crefname{appendix}{Appendix}{Appendices}
\crefname{example}{example}{examples}
\Crefname{example}{Example}{Examples}
\crefformat{enumi}{#2#1#3}
\Crefformat{enumi}{#2#1#3}
\crefrangeformat{enumi}{#3#1#4--#5#2#6}
\Crefrangeformat{enumi}{#3#1#4--#5#2#6}
\newcommand{\SRB}[2]{\operatorname{SRB}_{#1}(#2)}
\newcommand{\Smith}[2]{\operatorname{Smith}_{#1}(#2)}
\newcommand{\topc}[2]{\operatorname{top}_{#1}(#2)}
\newcommand{\supp}[1]{\operatorname{supp}(#1)}

\DeclarePairedDelimiter{\set}{\{}{\}}
\DeclarePairedDelimiter{\card}{\lvert}{\rvert}
\DeclarePairedDelimiterX{\setbuilder}[2]{\{}{\}}{#1\mathrel{:}#2}

\newcommand{\voterpref}[1]{\succ_{#1}}
\newcommand{\majoritypref}{\succ_M}
\newcommand{\binarybeats}[1]{\triangleright_{#1}}
\newcommand{\majoritymargin}[3]{m_{#1}(#2,#3)}

\newcommand{\restrictto}[2]{#1|_{#2}}
\newcommand{\omitcandidate}[2]{#1^{-#2}}

\newcommand{\electoralrule}[1]{F_{#1}}
\newcommand{\residualrule}[1]{G_{#1}}
\newcommand{\possiblewinners}[2]{W_{#1}(#2)}
\newcommand{\quota}[2]{q_{#1#2}}
\newcommand{\countvectors}[2]{\mathcal K_{#1}(#2)}
\newcommand{\binarygraph}[2]{T_{#1}(#2)}
\newcommand{\eligiblecandidates}[2]{E_{#1}(#2)}
\newcommand{\smithsupporters}[3]{C_{#3}^{#1}(#2)}

\newcommand{\canonicalprofile}[2]{R_{#2}^{#1}}
\newcommand{\countprob}[2]{h_{#2}^{#1}}
\newcommand{\dissenter}[2]{\chi_{#1#2}}

\title{The Smith Random Ballot}
\author{Grant Molnar}
\date{December 8, 2026}
\begin{document}
\maketitle
\begin{abstract}
When citizens disagree about whom to elect to a single public office, whose judgment should prevail? We argue that the impartiality principle recommends giving each citizen an equal chance to choose, while the majoritarian principle requires us to exclude candidates outside the Smith set. Together, these principles lead us to Smith Random Ballot: draw one ballot at random and elect its highest-ranked Smith candidate. We defend this procedure as our presumptive choice, give an axiomatic characterization, and examine its mathematical properties, strategic vulnerability, and prospects for public acceptance.
\end{abstract}

\section{Introduction}
\label{sec:introduction}

Electing a single person to public office is a peculiar business. Candidates vie for the favor of multitudes of citizens (hundreds! millions! hundreds of millions!). Citizens ponder who is worthy to hold office, and disagree on the matter, often vehemently. At the end of the day, only one candidate can hold the office, and all of us must accept the result. Social choice theory is dedicated to studying how best to reconcile everyone's preferences. Alas, then, that the discipline is defined by its impossibility theorems \cite{Arrow1951,Gibbard1973,Satterthwaite1975}! Many of its best hopes contradict one another. Nevertheless, if we are to live in a civilization together, we must grapple with that old and insurmountable question: by what right does one person's political judgment prevail over another's?

If we accept that the citizens have equal standing and there is no compelling reason to prefer one of their judgments to any other, why shouldn't we give each citizen the same chance to choose the officeholder? Drawing a ballot at random spares us the onerous business of identifying the most discerning voter, as well as the dubious pretension that every electorate has a well-defined consensus. This is the \emph{random ballot} rule, sometimes called random dictatorship \cite[p.~151]{Saunders2010}. Amar makes a compelling case for electing legislators by random ballot \cite[pp.~1292--1293, 1303--1304]{Amar1984}, but we are concerned with a singular office like president or governor, and cannot safely borrow his argument. Our defense rests on the \emph{impartiality principle}: once all legitimate reasons bearing on a decision have been given their due, whatever choice remains ought to be settled by lottery \cite[pp.~82--84]{Stone2011}. The random ballot also has a number of technical virtues, including strategy-proofness, i.e. that no citizen can benefit
by misrepresenting her preferences \cite[p.~666]{Gibbard1977}.

Our readers are no doubt formulating the obvious objection. Suppose an election has a candidate whom a majority prefers to every one of her opponents. Are we really prepared to elect some other person, merely because we happened to draw a dissenting ballot? Rest assured, we are not. Indeed, we go further: even when majority preferences cycle, they need not be vacuous. Perhaps three candidates defeat one another in a cycle, but all three defeat a fourth. The majority comparisons give us no winner among the first three, yet they give us a perfectly good reason to reject the fourth. The \emph{Smith set} is the smallest nonempty set whose members each defeat every candidate outside it, and the \emph{majoritarian principle} says that we should not elect a candidate outside of the Smith set.

As the majoritarian principle has legitimate bearing on who we elect, the scope of the impartiality principle is restricted. We let majority rule determine the candidates who remain eligible, and then let a randomly chosen citizen decide between those candidates. More precisely, \emph{Smith Random Ballot} selects one ballot uniformly and elects its highest-ranked candidate in the Smith set. When there is a Condorcet winner, the Smith set contains only her and she wins outright. When majority rule leaves several survivors, no citizen loses her equal share in determining which one is elected.

We argue that Smith Random Ballot should be our presumptive method for choosing a candidate to hold a single political office. There may be some further principle of justice that legitimately has bearing on every such election, but we have not discovered it. There may also be good reasons to depart from the Smith Random Ballot in a particular election. In the meantime, our task is to establish why the impartiality principle and the majoritarian principle together support our rule, and to examine what follows once we accept them.

We are not the first to discover the Smith Random Ballot. In a voting-methods essay maintained since 2005, Kevin Venzke proposed \emph{Equal Majorities}: restrict the candidates to the Condorcet (doubly-augmented gross) Top Tier (CDTT), and then elect by random ballot \cite{Venzke2006}. On the domain of complete strict rankings and odd electorates considered here, the CDTT is exactly the Smith set, so Venzke's rule agrees with ours. So far as we know, however, we are the first to put forward a sustained philosophical defense of this procedure.

\section*{Acknowledgments}

ChatGPT has been a significant aid to me in finding the best sources to read, and in pushing back when my arguments have been too weak or porous. Nevertheless, both the thesis and the words you read here are mine.

\section{Why begin with a lottery?}
\label{sec:lottery}

Suppose Alice and Bob have equal claim on an indivisible prize--say, a seat on a lifeboat when the ship they are on is sinking. Giving it to both is impossible, and withholding it from both is wasteful. We could give it to Alice because her name comes first alphabetically, or to Bob because he jogs with us on Saturdays, but neither factor really bears on their claims. Why should Bob go without because of his name? Why should Alice go without because of our nepotism? Both Alice and Bob may agree to draw lots, however, because an equal chance of receiving the prize is the best surrogate we have for honoring both their claims. Saunders develops this argument for the allocation of indivisible goods in much greater detail, including the disadvantages of making allocations by irrelevant criteria or by ability to pay \cite[pp.~359--364]{Saunders2008}.

Why should we insist upon a lottery, rather than another more convenient procedure? Because, while we have no legitimate reason to prefer Bob to Alice, we may have illegitimate ones. A lottery prevents us from exercising such unjust reasons, and it prevents innocent but irrelevant facts like whose name comes first in the alphabet from affecting how the prize is allocated. Importantly, a lottery assures Alice and Bob that their case was not decided on prejudiced grounds. Stone calls this the \emph{sanitizing effect} of lotteries: they prevent reasons which ought to have no bearing on a decision from determining its outcome \cite[pp.~35--40]{Stone2011}.

Our assumption that Alice and Bob had equal claim on the prize is not a small one. A lottery is impartial in how it allocates a prize, but sometimes partiality is legitimate. If Alice, Bob, and Carl all want to board the same one-man lifeboat, but Carl is the person who foundered the vessel they are escaping, then a lottery between all three claimants disregards a difference that matters. We might first exclude Carl as having a lesser claim on escaping a problem he is culpable for, and then proceed to a lottery between Alice and Bob. More broadly, we concur with Stone that we must first take account of relevant reasons for allocating a benefit. We should only resort to a lottery if those proper reasons still leave us with incompatible but commensurate claims \cite[pp.~78--84]{Stone2011}. Reasons matter. That is why we refuse to invent new excuses once the legitimate reasons have run out.

Suppose Bob wins the draw. What has Alice received? Perhaps her equal chance of winning was the closest available substitute for satisfying her claim \cite[pp.~359--360, 367--368]{Saunders2008}. Or perhaps the chance compensated her for nothing, and the justice of the lottery resides in the fact that we favored neither claimant for an irrelevant reason \cite[pp.~82--84]{Stone2011}. Either way, we must respect Alice's claim even if we cannot fully satisfy it. Justice constrains how we choose between her and Bob, and in this case those constraints lead us to a lottery.

That is enough pontificating about lifeboats and abstract indivisible goods. Let us return to political representation.

Who, exactly, has a claim on the outcome of an election? Not the candidates! As Daniel Webster observed, ``Nothing is more unfounded than the notion that any man has a right to an office'' \cite[p.~4]{Webster1853}. The relevant claimants here are the citizens. Each citizen has a claim, as a political equal, to participate in deciding who should wield public authority over them and in their name. Whatever the merits of their individual opinions, we should hesitate before assigning one citizen's judgment greater authority than another's.

We have arrived at the \emph{random ballot} rule \cite[p.~122]{Stone2011}. In this procedure, we choose one citizen at random and permit her to name the officeholder. Since elections already record each citizen's judgment, we may equivalently draw one ballot uniformly at random and elect the candidate ranked first on it. Thus, if there are $n$ citizens, and $k$ of them rank a particular candidate first, then that candidate wins with probability $k/n$. The citizens receive equal chances to decide, though the candidates do not receive equal chances to win \cite[p.~151]{Saunders2010}. As Saunders reminds us, democracy is government ``by the people, not merely for the people'' \cite[pp.~158--159]{Saunders2010}.

\section{Majority rule and the Smith set}
\label{sec:majority}

The impartiality principle that recommends the ballot lottery also restrains it. We should use a lottery only after giving legitimate reasons their due. So far, we have considered the claims of citizens individually. Might their judgments, taken together, give us reasons for choosing that none of them could give us alone?

We think so. Indeed, suppose that Alice, Bob, and Carl all want the last seat in a lifeboat, and Alice wins the lottery and boards. In this case, Bob and Carl have not received what they wanted in the slightest. But suppose instead that all three are safe on dry land, and Alice and Bob both prefer Fitzwilliam to serve as president, whereas Carl prefers George. Our three citizens agree to choose their leader by random ballot; Alice wins the lottery and gets her wish. But something queer has happened. Although Alice is the one who exercised decisive authority, Bob also gets the outcome he wants!

Alice and Bob might not have arrived at their preference independently. Perhaps Bob at first preferred George, but upon hearing Alice's testimony, he is persuaded to join her in supporting Fitzwilliam instead. These two have reconciled their judgments, and can now act on them together. But under a random ballot, no consensus short of unanimity can make Fitzwilliam's victory categorical rather than probable. We concur with Christiano that when enough citizens come together to discuss and decide on a matter, they should be able to make their agreement binding \cite[chap.~3, pp.~108--111]{Christiano2008}.

Suppose first that there are only two candidates. How many among $n$ voters must agree to decide between them? If $q$ voters suffice for a binding coalition and $2q\le n$, then we could well have incompatible obligations on the same polity. We cannot be obliged to commit a contradiction, so $q > n/2$. On the other hand, if $q > (n + 1)/2$, some divisions of the electorate would leave a political question undecided. These two requirements together give us
\[
q = \frac{n+1}{2}
\]
when $n$ is odd. A simple majority is the smallest coalition that can be decisive without conflicting entitlements, and the only uniform threshold that gives one side decisive authority in every binary division.

A democratic threshold should also be publicly intelligible \cite[chap.~2, pp.~48--53]{Christiano2008}. Simple majority is the first threshold at which competing coalitions cannot both prevail. A quota of 60 in an electorate of 101 may be easy to count, but its political significance is not similarly apparent. Schelling's account of focal points emphasizes the value of this common recognition \cite[pp.~54--58]{Schelling1960}.

Locke put the idea succinctly: ``the act of the majority passes for the act of the whole'' \cite[Second Treatise, \S96]{Locke1690}. A majority decision binds dissenters because they belong to a political community, and a polity must be able to act despite disagreement. Even if the majority decision is mistaken, it still is legitimated as the will of the people, subject always to the rights and equality that sanction that authority \cite[chap.~6, pp.~243--245, 250--252]{Christiano2008}.

Are there any alternative decisive democratic procedures? Not really, not with only two candidates. Suppose a binary voting rule does not depend on chance (determinacy), always chooses a candidate (decisiveness), treats all voters alike (anonymity), treats both candidates alike (neutrality), and never penalizes a candidate for gaining support (monotonicity). For an odd electorate with strict preferences, May's theorem establishes that the only such voting rule is majority rule \cite[pp.~681--683]{May1952}\cite[Prop.~2.2]{Zwicker2016}.

With three or more candidates, matters get messier \cite[pp.~51--53]{Risse2004}. These three circumstances may coexist: $a$ defeats $b$, $b$ defeats $c$, and $c$ defeats $a$. These three majority judgments cannot all be given decisive effect. Does that render majority rule moot? Not necessarily. Suppose $a$, $b$, and $c$ all defeat $d$. If we elected $d$ over $a$, $b$, and $c$, we would be disregarding the majority judgment thrice over. We need not resolve our disagreements about the merits of $a$, $b$, and $c$, in order to exclude $d$.

We thus feel justified in applying the majoritarian principle to sets of candidates. A nonempty set $D$ is \emph{dominant} if every candidate in $D$ defeats every candidate outside it \cite[pp.~380--381]{Ward1961}. The majority comparisons justify restricting our choice to any such set.

Does this commitment entail contradiction? Indeed not. Dominant sets are ordered by inclusion. If neither $D$ nor $E$ contained the other, we could choose $x \in D \setminus E$ and $y \in E \setminus D$. Dominance would then require both $x$ to defeat $y$ and $y$ to defeat $x$, which is impossible. Since the full candidate set is trivially dominant, the finite collection of dominant sets has a unique smallest member. This is the \emph{Smith set} $S$ \cite{Smith1973}.

By restricting our choice to $S$, we have honored every restriction that the majoritarian principle imposes upon us. Can we narrow our choice further? Perhaps, but we would need to adduce some other principle to do so. The fallibility and diversity of political judgment are good reasons to demand that justification rather than accept a rule merely because it renders a determinate judgment \cite[chap.~3, pp.~118--121]{Christiano2008}. Among the candidates that remain, we therefore resort to the ballot lottery justified in the preceding section.

\section{The Smith Random Ballot}
\label{sec:rule}

We are ready to define the Smith Random Ballot (SRB) formally. Let $A$ be a finite nonempty set of candidates, and let $V$ be a finite electorate with odd cardinality $n\coloneqq \card{V}$. Each voter $i \in V$ submits a complete strict ranking $R_i$ of $A$; we write $R = (R_i)_{i\in V}$ for the profile of all votes and $x \voterpref{i} y$ when voter $i$ prefers $x$ to $y$. We assume that $n$ is odd so that no pairwise contest ends in a tie, and we do not permit indifference or truncated ballots here.

For candidates $x,y \in A$, define the pairwise majority margin by
\[
 \majoritymargin{R}{x}{y} \coloneqq \card{\setbuilder{i \in V}{x \voterpref{i} y}} - \card{\setbuilder{i \in V}{y \voterpref{i} x}}.
\]
We write $x \majoritypref y$ if $\majoritymargin{R}{x}{y} > 0$, and let $\Smith{A}{R}$ denote the Smith set of the majority tournament on $A$. The restriction uses only who defeats whom, not the numerical margins. If $B \subseteq A$ is nonempty, write $\topc{R_i}{B}$ for voter $i$'s favorite candidate in $B$.

\begin{quote}
\textbf{Smith Random Ballot.} Compute $\Smith{A}{R}$, draw one voter $J$ uniformly from $V$, and elect $\topc{R_J}{\Smith{A}{R}}$.
\end{quote}

Write $\SRB{A}{R}$ for the resulting lottery. The probability that a candidate $x \in A$ wins is therefore
\[
 \SRB{A}{R}(x) = \frac{1}{n}\card[\big]{\setbuilder{i \in V}{\topc{R_i}{\Smith{A}{R}} = x}}.
\]

Two special cases are especially notable. If there is a Condorcet winner, the Smith set is a singleton and the random draw is immaterial. If the Smith set is the entire agenda, we simply draw a ballot as in unrestricted random ballot.

\begin{example}\label{ex:rule-illustration}
Consider these five voters:
\[
\begin{array}{c|l}
\text{Voter} & \text{Ranking}\\\hline
1 & a\succ b\succ c\succ d\\
2 & b\succ d\succ c\succ a\\
3 & c\succ a\succ d\succ b\\
4 & d\succ b\succ c\succ a\\
5 & c\succ a\succ b\succ d
\end{array}.
\]
The majorities prefer $a$ to $b$, $b$ to $c$, and $c$ to $a$, but each of $a,b,c$ defeats $d$ by $3$--$2$. Thus $\Smith{A}{R}=\set{a,b,c}$. Ordinary random ballot would give $a,b,c,d$ probabilities $(1/5,1/5,2/5,1/5)$, respectively. Under our rule, the fourth ballot chooses $b$ instead of $d$, and the probabilities become $(1/5,2/5,2/5,0)$. This is what we wanted. Majority rule excludes $d$, while every citizen retains her full share of authority over the candidates who remain.
\end{example}

\section{Axiomatic characterization and properties}
\label{sec:properties}

In \Cref{sec:majority}, five rather modest demands on a binary voting rule sufficed to characterize majority rule on agendas with two candidates. We now similarly characterize the Smith Random Ballot.

We fix an infinite set $X$ of prospective candidates. We write $V$ for the electorate who will decide between these candidates. We write $n\coloneqq \card{V}$ for the size of this electorate, which we presume to be odd and at least 3. We call any finite nonempty subset $A \subseteq X$ an \emph{agenda}. As in \Cref{sec:rule}, a profile $R = (R_i)_{i \in V}$ on $A$ consists of a complete strict ranking of $A$ for each voter $i \in V$. An electoral rule $F=(\electoralrule{A})$ assigns to every profile $R$ on an agenda $A$ a lottery $\electoralrule{A}(R)$ on $A$. The electorate is implicit in the profile. If $B \subseteq A$ is nonempty, we write $\restrictto{R}{B}$ for the profile obtained by restricting each voter's ranking to $B$.

What demands should we make of our electoral rule? By the equal standing of the citizens (\Cref{sec:lottery}), it should not matter which citizen submits which ballot. Interchanging the ballots of any two citizens should leave the lottery unchanged (\emph{voter anonymity}; \Cref{ax:behavioral-anonymity}).

We briefly attend to binary agendas, i.e.\ agendas of the form $A = \set{x,y}$ with $x \ne y$. On such agendas, we demand that one candidate be elected with certainty (\emph{binary resoluteness}; \Cref{ax:behavioral-binary-resoluteness}), and that a candidate so elected remain the winner if a voter changes her ballot in that candidate's favor (\emph{binary monotonicity}; \Cref{ax:behavioral-binary-monotonicity}). These conditions, together with voter anonymity and the neutrality condition of May's theorem, would suffice to establish majority rule.

For now, however, we will distract our readers from neutrality by turning again to general agendas $A$. We would like to distinguish candidates whom we exclude by our collective judgment from those whom no citizen elects in the exercise of her individual judgment. We write $x\binarybeats{R} y$ if $x$ is elected with certainty on the binary agenda $\set{x,y}$ at the restricted profile $\restrictto{R}{\set{x,y}}$. By binary resoluteness, these comparisons constitute a tournament $T=\binarygraph{A}{R}$ on $A$. We call a candidate \emph{collectively possible} in $T$ if there is some electorate of odd size at least three and some profile with these binary judgments at which she has positive probability of election, and let $\possiblewinners{A}{T}$ consist of all such candidates.

\begin{example}\label{ex:collective-possibility}
    Let $A = \set{a, b, c, d}$, and consider three ballots $a\succ b\succ c\succ d$, $b\succ c\succ d\succ a$, and $c\succ d\succ a\succ b$. The majority tournament contains the cycle $a\to b\to c\to d\to a$, so the Smith set is the entire agenda, but under SRB, $d$ has probability zero. We adjoin a ballot ranking $d$ first and its exact reversal to obtain an electorate of five voters. The contributions of these two ballots to each pairwise majority margin cancel, so the majority tournament is unchanged, and $d$ now has probability at least $1/5$. Thus under SRB, $\possiblewinners{A}{T} = \set{a,b,c,d}$.
\end{example}

More generally, for any member $x$ of the Smith set, we may adjoin a ballot ranking $x$ first and its reversal without changing any pairwise majority margin. Thus under SRB every member of the Smith set is collectively possible, even though some may have probability zero at a particular profile.

Suppose now that $x$ is collectively possible but $y$ is not. The presence or absence of other candidates may give us occasion to reconsider admitting $x$, but surely we should not reverse our judgment between $x$ and $y$. Thus we should not admit $y$ while excluding $x$ on any other agenda containing both, provided that all binary judgments are consistent across the two agendas. This is the \emph{weakened weak axiom of revealed preference} (weakened WARP) of Ehlers and Sprumont \cite[\S2, p.~89]{EhlersSprumont2008}.

In particular, suppose that all candidates other than $x$ and $y$ withdraw. If $y\binarybeats{R} x$, we would admit $y$ alone, contrary to weakened WARP. Thus every collectively possible candidate defeats every collectively impossible candidate, and the set of collectively possible winners is always dominant. Conversely, this condition suffices to establish weakened WARP. We therefore demand that every candidate who defeats a collectively possible candidate be herself collectively possible (\emph{justification of collective exclusion}; \Cref{ax:behavioral-collective-exclusion}).

If we stopped there, we might have $\possiblewinners{A}{T}=A$ whenever $A$ has at least three candidates. We demand more of our electoral rule than this. A candidate chosen over each of her opponents on their respective binary agendas should be elected with certainty (\emph{binary dominance consistency}; \Cref{ax:behavioral-binary-dominance}).

\begin{example}\label{ex:weak-contraction-consistency}
    Let $A = \set{a,b,c,d}$, and suppose that $a \binarybeats{R} b$, $b \binarybeats{R} c$, $c \binarybeats{R} a$, and that all three defeat $d$ in the binary judgments. Upon the withdrawal of any one of $a$, $b$, and $c$, we have a candidate other than $d$ who defeats every remaining opponent and is therefore elected with certainty. If we gave $d$ some chance of election on the full agenda, we would thus be admitting a candidate whom, upon the withdrawal of any of her opponents, we would reject in favor of someone who defeats her. Why would we do this?
\end{example}

Suppose that whenever one of $d$'s opponents withdraws, the only candidates with a chance of election are those who defeat $d$ in their respective binary contests. We demand that $d$ have no chance of election on the original agenda (\emph{contraction-based majority exclusion}; \Cref{ax:behavioral-majority-exclusion}).

The modesty of this condition is forced on us by common sense. We dare not demand that a candidate retain her chance of election upon the withdrawal of every one of her opponents.

\begin{example}\label{ex:weak-contraction-consistency-sufficiency}
    Let $A = \set{a, b, c}$, and suppose $a \binarybeats{R} b$, $b \binarybeats{R} c$, and $c \binarybeats{R} a$. By justification of collective exclusion, all three candidates must be collectively possible. Removing $c$ makes $a$ the certain winner and excludes $b$, but removing $a$ instead makes $b$ the certain winner. We cannot require $b$ to survive both deletions!
\end{example}

We already know that our set of collectively possible winners contains the smallest nonempty dominant set $S$ of the binary tournament, its \emph{top cycle}. We prove equality by induction on the size of the agenda. If $\card{S}=1$, binary dominance consistency gives equality. Now let $\card{S}>1$, and suppose that only members of the top cycle can be elected on every smaller agenda. For $y\notin S$, deleting any candidate other than $y$ leaves a nonempty dominant set consisting of the remaining members of $S$. By induction, every candidate with a chance of election on any such agenda defeats $y$, so contraction-based majority exclusion excludes $y$ on the original agenda too. This holds at every profile realizing $T$, so $\possiblewinners{A}{T}=S$. This argument adapts the top-cycle characterization of Ehlers and Sprumont \cite[Theorem~1]{EhlersSprumont2008}, replacing their weak contraction consistency by a weaker condition on lotteries (see \Cref{lem:boundary}).

We have determined which candidates are collectively possible given the binary judgments. How should we distribute the chances of election among them? We make two further demands of our electoral rule.

Suppose a citizen interchanges two adjacent candidates $x$ and $y$ on her ballot, but the set of collectively possible winners remains the same. Her change of mind should not affect the prospect of any other candidate (\emph{locality of individual judgment}; \Cref{ax:behavioral-locality}). This is a conditional form of Gibbard's pairwise responsiveness \cite[Definition~6]{Gibbard1977}.

Suppose that every citizen ranks $x$ immediately above $d$. Thus every citizen prefers $x$ to $d$, and regards them in precisely the same way relative to every other candidate. In this case, we demand that the withdrawal of $d$ leaves the probabilities of all other candidates unchanged; in particular, $d$ must have had no chance of election (\emph{subordinate-clone contraction}; \Cref{ax:behavioral-clone-contraction}). We demand this even if $d$ is collectively possible. For a related condition on deterministic choice correspondences, see \cite[p.~813]{Ozturk2020}.

On a binary agenda, subordinate-clone contraction implies \emph{binary unanimity}. A candidate whom every citizen prefers to her sole opponent is elected with certainty. Thus by voter anonymity, binary resoluteness, and binary monotonicity, for each electorate size and each ordered pair of distinct candidates $x,y$, there is a quota $\quota{x}{y}\in\set{1,\ldots,n}$ such that $x$ defeats $y$ precisely when at least $\quota{x}{y}$ citizens prefer $x$ to $y$. By binary resoluteness, $\quota{x}{y}+\quota{y}{x}=n+1$ (see \Cref{lem:quota}).

We thank our readers for letting us hold off so long in imposing a neutrality assumption, and now confess we will not ever impose such an axiom. Our demands already suffice to establish majority rule on binary agendas (\Cref{prop:neutral}). Thus the set of collectively possible winners is precisely the Smith set. Moreover, our demands suffice to determine how the chances of election are distributed among its members. Each citizen has an equal chance of electing her favorite Smith candidate.

\begin{theorem}[Behavioral characterization]\label{thm:behavioral-characterization}
The unique electoral rule satisfying \Crefrange{ax:behavioral-anonymity}{ax:behavioral-clone-contraction} is Smith Random Ballot. For every profile $R$ on an agenda $A$ and every $x\in A$,
\[
 \SRB{A}{R}(x)=\frac{1}{n}\card[\big]{\setbuilder{i\in V}{\topc{R_i}{\Smith{A}{R}}=x}}.
\]
Moreover, the eight axioms are logically independent on the stated domain.
\end{theorem}

We state the eight axioms precisely and prove this theorem in \Cref{app:behavioral}, where we also establish their independence.

What else have we accomplished by adopting this rule?

\begin{corollary}\label{prop:properties}
Every electoral rule satisfying the eight axioms of \Cref{thm:behavioral-characterization} has the following properties.
\begin{enumerate}[label=\textup{(\roman*)}]
\item Anonymity and neutrality: permuting the voters leaves the lottery unchanged, and renaming the candidates correspondingly renames the lottery.
\item Homogeneity: replacing each voter with the same odd number of voters sharing her preferences leaves the lottery unchanged.
\item Smith efficiency: candidates outside the Smith set have zero winning probability.
\item\label{prop:properties-condorcet} Condorcet consistency: a Condorcet winner is elected with probability one.
\item\label{prop:properties-majority-last} Condorcet-loser and majority-last exclusion: on an agenda of at least two candidates, a candidate defeated by every opponent cannot win; in particular, a candidate ranked last by a strict majority cannot win.
\item\label{prop:properties-mutual-majority} The mutual-majority criterion: if a majority ranks every member of a nonempty set $D$ of candidates above every outsider, the winner belongs to $D$.
\item\label{prop:properties-pareto} Ex post Pareto efficiency: a candidate ranked below another candidate by every voter has zero winning probability.
\item\label{prop:properties-sharp-bound} Sharp probability bound: if the Smith set is non-singleton, then
\[
\SRB{A}{R}(x) \le \frac{n-1}{2n}
\]
for every $x\in A$, and this bound is sharp.
\item Stochastic-dominance efficiency on the Smith set: no other lottery supported on the Smith set weakly stochastically dominates the SRB lottery for every voter.
\item\label{prop:properties-monotonicity} Candidate monotonicity: raising a candidate on one ballot without changing the relative order of the other candidates cannot diminish her chance of election.
\item Weak contraction consistency: on an agenda of at least two candidates, for each candidate there is some opponent whose withdrawal does not diminish her chance of election.
\item\label{prop:properties-outsiders} Independence of Smith outsiders: removing a Smith outsider, or adding a candidate defeated by every member of the original Smith set, preserves the probabilities of the other candidates.
\item\label{prop:properties-clones} Clone consistency: if a candidate is replaced by a contiguous block of clones on every ballot in her former position, the other candidates' probabilities are unchanged, and the clones collectively receive the original candidate's probability.
\end{enumerate}
\end{corollary}

\begin{proof}
By \Cref{thm:behavioral-characterization}, the rule is Smith Random Ballot. Anonymity is one of our hypotheses, and neutrality follows from the neutrality of both the Smith set and the choice of its highest-ranked member on each ballot. If we replace each citizen with the same odd number of citizens sharing her preferences, both the pairwise majority margins and the counts of ballots selecting each Smith candidate are multiplied by the same factor. Neither the Smith set nor the lottery changes.

Only Smith candidates have a chance of election, and a Condorcet winner is the sole member of the Smith set. On an agenda of at least two candidates, a candidate defeated by every opponent is outside the Smith set, as in particular is a candidate ranked last by a majority. If a majority ranks every member of $D$ above every outsider, then $D$ is dominant and contains the Smith set. Finally, suppose every citizen prefers $x$ to $y$. If $y$ belongs to the Smith set, so does $x$, and no citizen would choose $y$ from it. Thus $y$ has no chance of election.

If at least $(n+1)/2$ citizens choose $x$ from the Smith set, then $x$ defeats every other member of the Smith set. Since $x$ also defeats every outsider, she is a Condorcet winner. To see that the bound is sharp, put $r=(n-1)/2$ and consider $r$ ballots ranking $a\succ b\succ c$, $r$ ranking $b\succ c\succ a$, and one ranking $c\succ a\succ b$. The majority comparisons cycle and both $a$ and $b$ have probability $\frac{r}{2r+1}$.

Let $S=\Smith{A}{R}$, and suppose a lottery $q$ supported on $S$ weakly stochastically dominates $\SRB{A}{R}$ for every voter. That is, for every voter and every candidate, $q$ gives at least as much probability as $\SRB{A}{R}$ to electing that candidate or someone the voter prefers. For each $x$ with $\SRB{A}{R}(x)>0$, some voter ranks $x$ highest in $S$. For this voter the probability of electing $x$ or someone she prefers to $x$ is $\SRB{A}{R}(x)$ under our lottery and $q(x)$ under $q$. Hence $q(x)\ge \SRB{A}{R}(x)$. But the probabilities of these candidates already sum to one under $\SRB{A}{R}$, so we must have $q=\SRB{A}{R}$.

Candidate monotonicity is established in \Cref{prop:candidate-monotonicity}. For weak contraction consistency, suppose $x$ has some chance of election. By \hyperref[lem:tournamentfacts-deletion]{\Cref*{lem:tournamentfacts}\ref*{lem:tournamentfacts-deletion}}, we may withdraw an opponent of $x$ so that the reduced Smith set contains $x$ and is contained in the original Smith set. Every citizen who formerly chose $x$ still chooses her. If $x$ had no chance of election in the first place, any opponent's withdrawal suffices. Independence of Smith outsiders and clone consistency are established in \Cref{prop:smith-outsider-independence,prop:clone-consistency}, respectively.
\end{proof}

In particular, a candidate either has less than an even chance of election or is elected with certainty. If a majority of the citizens agree on whom to elect from the Smith set, their candidate is a Condorcet winner. Also, to obtain a stochastic-dominance improvement on our lottery, we would have to give a chance of election to a candidate whom we have collectively excluded.

We have seen that a Smith candidate may have no chance of election. Is such a candidate as dispensable as a Smith outsider? Alas, no!

\begin{example}\label{ex:nonwinner-withdrawal}
Consider three ballots with rankings
\[
\begin{array}{c|l}
\text{Voter} & \text{Ranking}\\\hline
1 & a\succ b\succ c\succ d\\
2 & b\succ d\succ a\succ c\\
3 & c\succ d\succ a\succ b
\end{array}.
\]
The majority tournament contains the directed cycle $a\majoritypref b\majoritypref c\majoritypref d\majoritypref a$, so every candidate belongs to the Smith set. The resulting lottery gives $a,b,c$ probability $1/3$ each and $d$ probability zero. If $d$ withdraws, however, $a$ defeats both remaining candidates and is elected with certainty. Although $d$ had no chance of election, her presence in the contest mattered greatly.
\end{example}

Candidate $d$ is not a subordinate clone, for she is not ranked immediately below the same candidate on every ballot. Though no citizen chose her from the Smith set, the citizens' judgments concerning her helped determine the Smith set itself. Thus we have independence of Smith outsiders, but not independence of nonwinning alternatives.

Whose preferences should determine how the probability is divided among a block of clones? Under our rule, if the whole block belongs to the Smith set, only the citizens who choose from the block decide among the clones. Composition consistency would have us consult all the citizens, and so our rule does not satisfy it (\Cref{ex:cloning-composition}).

\section{Strategic vulnerability}
\label{sec:strategy}

Have we squandered the strategic virtues of the random ballot by restricting our choice to the Smith set? We suppose that each citizen has a utility function inducing her sincere ranking of the candidates, and evaluates lotteries by their expected utility. A rule is \emph{strategy-proof} if no citizen can increase her expected utility by misrepresenting her preferences, whatever her utility function and whatever the other citizens report. Equivalently, whatever she reports, the sincere lottery must weakly stochastically dominate the altered lottery according to her sincere ranking.

\begin{proposition}\label{prop:condorcet-strategic-impossibility}
No Condorcet-consistent electoral rule is strategy-proof.
\end{proposition}

\begin{proof}
Consider three ballots
\[
 a\succ b\succ c,\qquad b\succ c\succ a,\qquad c\succ a\succ b.
\]
If there are more than three voters, we give the others ballots in mutually reversed pairs, leaving the majority margins unchanged. Write $p$ for the lottery on this profile. Some candidate must have a chance of election, and by cyclically permuting the names we may suppose that $p(c)>0$. If the first voter reports $b\succ a\succ c$ then $b$ will become the Condorcet winner. Suppose her utilities for $a,b,c$ are $1,t,0$, respectively, where $0<t<1$. Her gain in expected utility is
\[
 t-p(a)-tp(b).
\]
As $t$ approaches one, this approaches $p(c)>0$. Thus if she likes $b$ nearly as well as $a$, she does better to misrepresent her preferences.
\end{proof}

We cannot, then, demand both Condorcet consistency and strategy-proofness. But strategic manipulations of the Smith Random Ballot must be of a very particular form.

\begin{proposition}\label{prop:smith-conditioned-strategy-proofness}
Under Smith Random Ballot, no citizen can benefit from misreporting her preferences while preserving the Smith set.
\end{proposition}

\begin{proof}
If the Smith set is unchanged, the citizen's misreport matters only if we draw her ballot. But in that event she does best to elect her favorite Smith candidate, which is precisely what her sincere ballot does.
\end{proof}

The strategic resilience in \Cref{prop:smith-conditioned-strategy-proofness} may be achieved in other ways. For example, we could give every member of the Smith set the same chance of election. No citizen could then benefit by misrepresenting her preferences without changing the Smith set, for once we have determined that set we pay no further heed to her preferences. Philosophically, this would give candidates rather than voters equal claim on the outcome of an election, contrary to our argument in \Cref{sec:lottery}. Mathematically, this could give a subordinate clone a chance of election, contrary to \Cref{ax:behavioral-clone-contraction}.

\begin{theorem}\label{thm:strategic-characterization}
Smith Random Ballot is the unique Smith-efficient electoral rule satisfying voter anonymity, subordinate-clone contraction, and strategy-proofness with respect to misreports preserving the Smith set.
\end{theorem}

\begin{proof}
Suppose a voter interchanges two adjacent candidates $a,b$ without changing the Smith set. We apply strategy-proofness first with one ranking as her sincere ranking and then with the other. Any initial segment common to the two rankings must receive the same total probability under both lotteries, since neither lottery can give it more probability than the other. By taking successive differences we find that only the probabilities of $a$ and $b$ can change. Thus we have locality of individual judgment whenever the Smith set is unchanged, and \Cref{cor:smith-locality-characterization} applies.

The converse follows from \Cref{cor:smith-locality-characterization,prop:smith-conditioned-strategy-proofness}.
\end{proof}

A social choice theorist who attacks the Smith Random Ballot for being strategically vulnerable must be wary, lest she topple the majoritarian principle as well.

\section{Chance and legitimacy}
\label{sec:legitimacy}

Imagine again that there are three candidates, and that $a$ defeats $b$, $b$ defeats $c$, and $c$ defeats $a$. If we want $a$ to be president, we need only put $b$ and $c$ to a vote, and then put the winner (that's $b$) to a vote against $a$. If we want $b$ to be president, we begin with $c$ and $a$ instead. We need not persuade a single citizen to change her mind! Indeed, if we list all the candidates in some order, put the first two to a vote, and successively pit the winner against the next candidate on the list, then we can elect any member of the Smith set by judiciously ordering the candidates \cite[pp.~144--145]{BredereckChenNiedermeierWalsh2017}. Every contest is settled by majority rule, yet the person who arranges the contests can decide the election.

We could prevent her from choosing the order in response to the votes by settling that order beforehand. But a candidate's place on a list bears no more on her claim to the presidency than Alice's place in the alphabet bore on her claim to a seat in the lifeboat. Here again we have occasion to avail ourselves of Stone's sanitizing effect (\Cref{sec:lottery}). The majority judgments settle what they can, and we entrust the remaining choice to one of the citizens, giving each the same chance to make it.

Perhaps our readers will grant the justice of our proposal and yet despair of its prospects. Would citizens consent to the use of a lottery in their elections? There is reason to hope so. In certain bargaining experiments, Bolton, Brandts, and Ockenfels gave their subjects the opportunity to reject an unequal division of money (in which case neither party received anything). The subjects were much less inclined to reject the very same division if it was prescribed by an impartial lottery than if it was prescribed by a biased lottery \cite[Study~2]{BoltonBrandtsOckenfels2005}. People can recognize the fairness of a procedure even when they stand to lose by it.

Of course, people are sometimes reluctant to entrust consequential decisions to chance, even when they can find no decisive reason to prefer one outcome to another. They are rather better disposed toward lotteries when they have occasion to suspect partiality in the decision maker \cite[Experiments~1 and~10]{KerenTeigen2010}. And where they believe that experts can discern good reasons for preferring some outcomes to others, they may quite reasonably prefer to consult the experts \cite[pp.~106, 110]{ThomasEtAl2026}.

It matters a great deal \emph{what} we propose to settle by lottery. Philipps asked scientists whether they would approve of allocating research grants by lot among all formally correct applications. Only 44 of the 224 respondents approved. If a scientific panel were first to assess the proposals and select those to be put in the lottery, however, 138 approved \cite[Table~3, p.~372]{Philipps2022}. Indeed, New Zealand's Explorer Grant program employs such a lottery, and 79 of 126 applicants who responded to a survey approved of its use for these grants \cite[pp.~4--6]{LiuEtAl2020}. In our proposal, too, we give legitimate reasons for choosing their due before resorting to chance.

In a survey experiment in Northern Ireland, Garry et al. asked respondents to imagine a citizens' assembly chosen by lot making a binding decision on a contentious question of language policy. Three quarters of the respondents presented with this assembly indicated that they could accept its decision, even if it ran contrary to their own views \cite[Study~2, Fig.~3]{GarryEtAl2022}. In our proposal, too, the lottery determines whose judgment shall prevail. But we do not entrust the whole decision to chance. Every citizen participates in establishing the Smith set, and often this settles the election outright.

Must the hapless citizen whose ballot we draw be thrust into the public eye? No. In practice, the drawing requires only the counts of ballots favoring each member of the Smith set. Suppose 101 citizens vote and the Smith set is $\set{a,b,c}$. Of these three candidates, 41 ballots rank $a$ highest, 35 rank $b$ highest, and 25 rank $c$ highest. We can announce that $a$ will win if we draw an integer from 1 through 41, $b$ if we draw one from 42 through 76, and $c$ otherwise. Drawing uniformly from the integers 1 through 101 gives us exactly the lottery of \Cref{sec:rule}, without our having to single out any citizen.

The citizens must be able to assure themselves that the votes have been counted correctly and that the drawing is impartial. We already have standards for auditable tabulation and ballot secrecy \cite[Requirements~9.1.4 and 10.2.2]{EACVVSG2021}. There is also a public process for evaluating cryptographic voting protocols \cite{EACE2E2025}. We can publish the assignment of numbers to candidates and the procedure for drawing before the random inputs are known \cite[\S\S2--3]{Eastlake2004}. Modern cryptography affords us means of generating public randomness without having to trust any one participant in particular \cite{ChoiArunTyagiBonneau2023}. We could even make a public ceremony of the drawing, so that the citizens can see for themselves how their votes and the drawing together determine who governs.

We have good reason to try the Smith Random Ballot.

\section{Further work}
\label{sec:further-work}

We have spared ourselves some difficulties by requiring an odd electorate and complete strict rankings. What happens if we relax these conditions? Even if some pairwise contests end in ties, there is still a smallest nonempty set whose members each strictly defeat every outsider. If we retain this definition of the Smith set, our rule on a tied binary agenda with strict rankings gives both candidates equal chances of election. If we permit indifference, we might count only strict preferences in our pairwise comparisons and draw lots among a citizen's favorite Smith candidates when we draw her ballot. We might similarly treat a truncated ballot as ranking all the omitted candidates jointly last. But if none of the candidates a citizen ranks belongs to the Smith set, should we draw lots among its members on her behalf, or draw another ballot? We should determine which of our axioms and conclusions survive these extensions of our domain.

A citizen who can change the Smith set may change the candidate selected by every other ballot. How much strategic leverage does this give her? We wonder which misreports are profitable, how large their gains can be, and how often opportunities arise as the electorate grows. How does our rule fare in these respects relative to other rules that honor the majoritarian principle? Candidate entry, withdrawal, and abstention present related questions.

Public acceptance calls for a different investigation. The evidence considered in \Cref{sec:legitimacy} suggests that people can recognize the justice of using chance in consequential decisions, but we do not yet know whether they would accept Smith Random Ballot in a political election. We should find out. Citizens ought to be shown the majority restriction and the residual ballot lottery, not merely asked whether they approve of a ``random election.'' We can then test whether they recognize the resulting procedure as fair, whether they accept an outcome they dislike, and whether a public, verifiable drawing strengthens their confidence in it.

The larger question is whether some other democratic principle warrants restricting the lottery still further. Many voting rules have attractive mathematical properties, and there is no shortage of ways to break a majority cycle. But which of the principles embodied in these rules, if any, give us good reason to deny a citizen the chance to elect her favorite Smith candidate? We should identify the most compelling of these principles, ascertain what they demand of us, and consider what we ought to do when their demands conflict. Perhaps we will arrive at a more restrictive electoral procedure, and perhaps we will remain with the Smith Random Ballot. We mean to find out which.

\clearpage
\appendix
\crefalias{section}{appendix}
\section{Characterizing the residual lottery}
\label{app:axioms}

We suppose for the moment that the Smith set is the entire agenda--perhaps because we have already rejected every candidate who was not in the Smith set (see \Cref{cor:smith-conditioned-characterization} below). In this appendix, we characterize the lottery that gives each citizen an equal chance of electing her favorite candidate on this restricted domain.

As in \Cref{sec:properties}, we fix an infinite universe $X$ of candidates and an electorate $V$ of size $n\coloneqq \card{V}=2r+1\ge 3$. We say a strict-ranking profile $R$ on a finite nonempty agenda $A\subseteq X$ is \emph{full-Smith} if $\Smith{A}{R}=A$, or equivalently if its majority tournament is strongly connected. For each such profile $R$ on $A$, we let $\residualrule{A}(R)$ be a lottery on $A$. For $d\in A$ with $\card{A}\ge2$, we write $\omitcandidate{R}{d}\coloneqq \restrictto{R}{A\setminus\set{d}}$. When we compare lotteries on different agendas, we extend the smaller lottery by zero to the larger agenda.

We impose three conditions on the family $G=(\residualrule{A})$:
\begin{enumerate}[label=\textup{(\roman*)}]
\item \label{ax:residual-anonymity} \emph{Voter anonymity.} Permuting the voters leaves the lottery unchanged.
\item \label{ax:residual-locality} \emph{Locality of individual judgment.} If $R'$ is obtained from $R$ by interchanging adjacent candidates $a,b$ on one ballot, then $\residualrule{A}(R')(z)=\residualrule{A}(R)(z)$ for every $z\in A\setminus\set{a,b}$.
\item \label{ax:residual-clone-contraction} \emph{Subordinate-clone contraction.} If every voter ranks $c$ immediately above $d$ (so that $d$ is a subordinate clone of $c$), then $\residualrule{A}(R)=\residualrule{A\setminus\set{d}}(\omitcandidate{R}{d})$.
\end{enumerate}

For a counterpart of \Cref{ax:residual-locality} on the unrestricted domain, see Gibbard's pairwise responsiveness \cite[Definition~6]{Gibbard1977}; for a condition on choice correspondences akin to \Cref{ax:residual-clone-contraction}, see \cite[p.~813]{Ozturk2020}.

\begin{theorem}\label{thm:residual-characterization}
The unique family $G$ satisfying these three conditions is the random ballot on full-Smith profiles. In particular, for every such profile $R$ on $A$ and every $x\in A$,
\begin{equation}\label{eq:residual-characterization}
 \residualrule{A}(R)(x)=\frac{1}{n}\card[\big]{\setbuilder{i\in V}{\topc{R_i}{A}=x}}.
\end{equation}
\end{theorem}

On the unrestricted domain of strict rankings of at least three candidates, localizedness and unanimity together characterize mixtures of dictatorships, and anonymity then gives us the random ballot \cite[Theorem~4 and Corollary~1]{BrandtGregerRomen2026}. We cannot avail ourselves of unanimity so readily. If all the voters agree on their first choice, the Smith set contains only that candidate. We must show that the lottery is insensitive to the order of the candidates below first place in some other way.

\subsection{The irrelevance of lower preferences}

We begin with a useful observation about adjoining candidates to a full-Smith profile. If $R$ on $A$ is full-Smith and $\card{A}\ge3$, an extension of $R$ to $A\cup\set{d}$ is full-Smith if and only if $d$ defeats some member of $A$ and is defeated by another. Indeed, these two edges suffice to connect $d$ to every vertex of the original strongly connected tournament in both directions; if either edge is absent, strong connectivity is impossible.

In particular, if we adjoin a clone $d$ immediately above or immediately below some $c$ on every ballot, $d$ inherits the comparisons of $c$ against $A\setminus\set{c}$. Since $c$ has both a victory and a defeat among these candidates, the expanded profile is full-Smith. Deleting either $c$ or $d$ recovers $R$, up to relabeling.

\begin{lemma}\label{lem:residual-placement}
Let $R$ be a full-Smith profile on $A$, where $\card{A}\ge3$, and let $d\notin A$. Any two full-Smith extensions of $R$ to $A\cup\set{d}$ are connected by adjacent transpositions involving $d$ alone, through full-Smith extensions of $R$. We may hold fixed any ballot on which the extensions agree.
\end{lemma}

\begin{proof}
On each ballot we seek to move $d$ toward her prescribed position. An upward move can destroy strong connectivity only by depriving $d$ of her sole majority defeat, and a downward move only by depriving her of her sole majority victory. But $\card{A}\ge3$, so $d$ cannot have both a sole defeat and a sole victory. As long as we have moves to make in both directions, we can therefore make at least one of them.

Once all remaining moves are upward, the set of candidates whom $d$ defeats can only grow. It begins nonempty and, since the desired extension is full-Smith, ends as a proper subset of $A$. Thus we can complete the remaining upward moves. The case in which only downward moves remain is analogous.
\end{proof}

If a voter interchanges $a$ and $b$, locality allows probability to pass between $a$ and $b$ alone. How much probability passes between them may depend on the other ballots, but Gibbard's pairwise-isolation argument \cite[Lemma~3]{Gibbard1977} (see also \cite[Lemma~3]{Tanaka2003}) gives us considerable latitude to alter those ballots.

\begin{lemma}\label{lem:residual-commuting}
Suppose full-Smith profiles $R,R'$ differ by interchanging adjacent candidates $a,b$ on voter $i$'s ballot. Suppose full-Smith profiles $P,P'$ are obtained from $R,R'$, respectively, by the same adjacent transposition on another voter's ballot, interchanging a pair other than $\set{a,b}$. Then
\[
 \residualrule{A}(R')-\residualrule{A}(R)=\residualrule{A}(P')-\residualrule{A}(P).
\]
\end{lemma}

\begin{proof}
By locality, both differences vanish outside $\set{a,b}$. Without loss of generality, we may suppose $a$ is not involved in the second transposition. Then $\residualrule{A}(R)(a)=\residualrule{A}(P)(a)$ and $\residualrule{A}(R')(a)=\residualrule{A}(P')(a)$, whence
\[
 \residualrule{A}(R')(a)-\residualrule{A}(R)(a)=\residualrule{A}(P')(a)-\residualrule{A}(P)(a).
\]
As the coordinates of each difference sum to zero, the two differences agree at $b$ as well.
\end{proof}

Tanaka uses this argument to move a candidate to first place on every ballot \cite[Lemma~3]{Tanaka2003}. Unfortunately, we cannot do this and remain on our domain. But we can adjoin a candidate and make one of the transposed candidates her subordinate clone. If we can arrange for that candidate to have probability zero before and after the transposition, the other candidate's probability cannot change either.

\begin{lemma}\label{lem:residual-lower}
If two full-Smith profiles on $A$ differ only by an adjacent transposition below first place, their lotteries coincide.
\end{lemma}

\begin{proof}
Let $R,R'$ be the two profiles, and suppose voter $i$ interchanges $a,b$, with $c$ immediately above them on her ballot. Without loss of generality, her ranking in $R$ contains $c\succ a\succ b$. In both profiles, we adjoin $d\notin A$ immediately below $c$ on every ballot. We obtain full-Smith profiles $P,P'$ on $B\coloneqq A\cup\set{d}$, and by clone contraction $\residualrule{B}(P)=\residualrule{A}(R)$ and $\residualrule{B}(P')=\residualrule{A}(R')$.

We then move $d$ immediately above $a$ on every ballot except voter $i$'s, obtaining profiles $Q,Q'$. The two ballots of voter $i$ still contain
\[
\begin{array}{c|l}
 Q_i&c\succ d\succ a\succ b\\
 Q'_i&c\succ d\succ b\succ a.
\end{array}
\]
In $Q$, candidate $a$ is a subordinate clone of $d$, so $Q$ is full-Smith. By \Cref{lem:residual-placement}, we can pass from $P$ to $Q$ by adjacent transpositions involving $d$ alone, leaving voter $i$'s ballot fixed and preserving the full-Smith property.

We now perform the same transpositions beginning at $P'$. At every step, $d$ has precisely the same majority comparisons in the two profiles, for the only difference between them is the interchange of $a,b$ below $d$ on voter $i$'s ballot. Since the tournaments on $A$ are strongly connected in both profiles, and $d$ has both a majority victory and a majority defeat in the first, the second is full-Smith as well. Repeated application of \Cref{lem:residual-commuting} gives
\begin{equation}\label{eq:residual-transposition-transfer}
 \residualrule{B}(P')-\residualrule{B}(P)=\residualrule{B}(Q')-\residualrule{B}(Q).
\end{equation}

By clone contraction, $\residualrule{B}(Q)(a)=0$. We interchange $d,b$ on voter $i$'s ballot of $Q'$ to obtain a profile $Q''$ in which $a$ is again a subordinate clone of $d$. This is a full-Smith extension of $R'$, so $\residualrule{B}(Q'')(a)=0$. Locality gives $\residualrule{B}(Q')(a)=\residualrule{B}(Q'')(a)=0$. Since $Q,Q'$ differ only by the interchange of $a,b$, their lotteries agree outside $\set{a,b}$ by locality, at $a$ by the preceding argument, and hence at $b$ by normalization. By \eqref{eq:residual-transposition-transfer} and clone contraction, we obtain $\residualrule{A}(R)=\residualrule{A}(R')$.
\end{proof}

\subsection{Reduction to cyclic profiles}

We have shown that we can alter a voter's lower preferences without affecting the lottery, provided the profile remains full-Smith at each step. Let us see how far this takes us toward determining the lottery from first-place counts alone. For a full-Smith profile $R$ on $A$, we write $k_x$ for the number of voters ranking $x$ first. If $\card{A}\ge3$, we must have $k_x\le r$ for every $x\in A$, as otherwise $x$ would be a Condorcet winner. We put
\[
 \countvectors{A}{n}\coloneqq\setbuilder*{k\in\mathbb Z_{\ge0}^A}{\sum_{x\in A}k_x=n,\ k_x\le r\text{ for every }x\in A}.
\]
Conversely, we can realize every vector in $\countvectors{A}{n}$ by rotating any cyclic order of the candidates.

\begin{proposition}\label{prop:char-cyclic-realization}
Let $\card{A}=m\ge3$ and let $\pi=(a_0,\ldots,a_{m-1})$ be a cyclic order of $A$. For each $k\in\countvectors{A}{n}$, the profile $\canonicalprofile{\pi}{k}$ consisting of $k_{a_j}$ ballots
\[
 a_j\succ a_{j+1}\succ\cdots\succ a_{j-1}
\]
for each $j$ (indices taken modulo $m$) is full-Smith.
\end{proposition}

\begin{proof}
Only the $k_{a_j}$ voters ranking $a_j$ first prefer $a_j$ to $a_{j-1}$. As $k_{a_j}\le r$, the majority tournament contains the directed Hamiltonian cycle
\[
 a_0\to a_1\to\cdots\to a_{m-1}\to a_0.
\]
In particular, it is strongly connected.
\end{proof}

We call $\canonicalprofile{\pi}{k}$ the canonical profile for $k$ and $\pi$; by anonymity we need not specify which voters cast which ballots. By Camion's theorem (see \cite[\S4, p.~7]{Moon1968}), every strongly connected tournament has a directed Hamiltonian cycle. This gives us a convenient means of altering the lower preferences of a full-Smith profile.

\begin{lemma}\label{lem:char-canonicalization}
Let $R$ be a full-Smith profile on $A$, with $\card{A}\ge3$ and first-place counts $k$. If $\pi$ is the cyclic order of any directed Hamiltonian cycle of its majority tournament, then $\residualrule{A}(R)=\residualrule{A}(\canonicalprofile{\pi}{k})$.
\end{lemma}

\begin{proof}
We replace each ballot by the rotation of $\pi$ beginning with its original first choice. We can accomplish this by sorting the candidates in the order in which they appear in the desired ballot, using adjacent transpositions of inverted pairs. Each transposition reverses a comparison on which the two ballots disagree, and no comparison is reversed twice. Since their first choices agree, none of these transpositions involves first place.

We now consider an edge $a_{j-1}\to a_j$ of the Hamiltonian cycle. On a ballot beginning at $a_j$ the comparison is unchanged, while any other ballot on which $a_j$ is preferred to $a_{j-1}$ is altered to agree with the edge. Thus the number of voters who prefer $a_{j-1}$ to $a_j$ never decreases, and the Hamiltonian cycle survives every transposition. By \Cref{lem:residual-lower}, none of the transpositions affects the lottery. After replacing every ballot, we have $\canonicalprofile{\pi}{k}$ up to a permutation of the voters.
\end{proof}

\subsection{Determining the lottery}

It remains to determine $\residualrule{A}(\canonicalprofile{\pi}{k})$ for each cyclic order $\pi$. Since we can adjoin subordinate clones without changing the lottery on the original candidates, we may afford ourselves as many candidates as we please. With at least $n+1$ candidates, we can give one first-place vote to each of $n$ candidates and compare the value of a vote for one candidate with that of a vote for another.

\begin{proposition}\label{prop:char-own-count}
Let $\card{A}\ge n+1$ and let $\pi$ be a cyclic order of $A$. For each $z\in A$, there is a function $\countprob{\pi}{z}:\set{0,\ldots,r}\to[0,1]$ such that, for every $k\in\countvectors{A}{n}$,
\[
 \residualrule{A}(\canonicalprofile{\pi}{k})(z)=\countprob{\pi}{z}(k_z),\qquad \countprob{\pi}{z}(0)=0.
\]
\end{proposition}

\begin{proof}
Suppose $k,k'\in\countvectors{A}{n}$ and $k'$ is obtained from $k$ by transferring one vote from $x$ to $y$. By anonymity we may arrange that $\canonicalprofile{\pi}{k}$ and $\canonicalprofile{\pi}{k'}$ differ in a single ballot, beginning at $x$ in the former profile and at $y$ in the latter. We first move $y$ up the ballot to first place. All the comparisons so reversed disagree with the desired ballot, on which $y$ comes first. We then sort the remaining candidates as in the proof of \Cref{lem:char-canonicalization}. By \Cref{prop:char-cyclic-realization}, each edge of the Hamiltonian cycle has majority support at both profiles, and along the way we change any given comparison at most once. Thus every intermediate profile is full-Smith. Only the interchange of $x$ and $y$ involves first place. The other transpositions leave the lottery unchanged by \Cref{lem:residual-lower}, and locality ensures that this one leaves the probability of every third candidate unchanged.

Now let $k,\ell\in\countvectors{A}{n}$ with $k_z=\ell_z$. If $k\ne\ell$, there are $x,y\ne z$ with $k_x>\ell_x$ and $k_y<\ell_y$. We transfer a vote from $x$ to $y$, obtaining another vector in $\countvectors{A}{n}$ without affecting the probability of $z$. Repeating, we arrive at $\ell$. Every integer $j$ from $0$ to $r$ occurs as $k_z$: we give $z$ precisely $j$ votes and distribute the other $n-j$ votes among distinct candidates in $A\setminus\set{z}$. Thus the probability of $z$ defines $\countprob{\pi}{z}$ on the indicated domain.

If $k_z=0$, the candidate immediately preceding $z$ in $\pi$ is immediately above $z$ on every ballot of $\canonicalprofile{\pi}{k}$. On deleting $z$, we recover a canonical profile on $A\setminus\set{z}$ (with the induced cyclic order), which by \Cref{prop:char-cyclic-realization} is full-Smith. Hence clone contraction forces $\countprob{\pi}{z}(0)=0$.
\end{proof}

\begin{proof}[Proof of \Cref{thm:residual-characterization}]
We first suppose that $\card{A}\ge n+1$ and fix $\pi$. We will determine the value of one first-place vote by giving each of $n$ candidates precisely one such vote. For any $n$-element subset $C\subseteq A$, the resulting count vector belongs to $\countvectors{A}{n}$. Normalization and \Cref{prop:char-own-count} give
\[
 \sum_{z\in C}\countprob{\pi}{z}(1)=1.
\]
Given distinct $x,y\in A$, we can choose $n-1$ further candidates and compare the two subsets obtained by adjoining $x$ or $y$. Thus all the values $\countprob{\pi}{z}(1)$ agree, and their sum over any $n$-element subset is one. Each is therefore $1/n$. Now for $1\le j\le r$, we take a vector giving $j$ votes to $z$ and one vote to each of $n-j$ distinct other candidates. We obtain
\[
 \countprob{\pi}{z}(j)+\frac{n-j}{n}=1,
 \qquad\text{whence}\qquad \countprob{\pi}{z}(j)=\frac{j}{n}.
\]
Thus \eqref{eq:residual-characterization} holds on every canonical profile, and by \Cref{lem:char-canonicalization} it holds on every full-Smith profile on $A$.

If $3\le \card{A}<n+1$, we choose a candidate and adjoin subordinate clones in succession until the agenda has $n+1$ candidates. Neither the Smith status of the original candidates nor any voter's first choice changes. We invoke \eqref{eq:residual-characterization} on the larger agenda and delete the clones in reverse order, retaining the lottery on the original candidates. For $\card{A}=1$, \eqref{eq:residual-characterization} is immediate, and $\card{A}=2$ is impossible for a full-Smith profile.

For the converse, the random ballot is anonymous. Interchanging adjacent candidates on one ballot can only transfer that ballot's probability between the two candidates, and deleting a subordinate clone leaves every ballot's first choice unchanged. Thus the random ballot also satisfies locality and contraction.
\end{proof}

\subsection{Smith-conditioned characterizations}

We have characterized the lottery when the Smith set is the entire agenda. We now extend our characterization to arbitrary profiles in two different ways. We can strengthen subordinate-clone contraction to permit the withdrawal of candidates outside the Smith set, and locality to accommodate changes in a voter's ballot that preserve the Smith set. Or we can assume Smith efficiency and retain the original locality and contraction conditions.

For each finite nonempty agenda $A\subseteq X$, we let $\electoralrule{A}$ assign a lottery on $A$ to every strict-ranking profile on $A$. We impose the following conditions on $F=(\electoralrule{A})$.

\begin{definition}[Smith-stable pairwise responsiveness]
Suppose $R,R'$ differ only in voter $i$'s ballot, have the same Smith set $S$, and satisfy $\topc{R_i}{S}=x$, $\topc{R'_i}{S}=y$, where $x$ and $y$ need not be distinct. Then $\electoralrule{A}(R')(z)=\electoralrule{A}(R)(z)$ for every $z\in S\setminus\set{x,y}$.
\end{definition}

\begin{definition}[Smith-never-top contraction]
Suppose $\card{A}\ge2$ and $d\in A$ satisfies $d\ne\topc{R_i}{\Smith{A}{R}}$ for all $i\in V$, and
\[
 \Smith{A\setminus\set{d}}{\omitcandidate{R}{d}}=\Smith{A}{R}\setminus\set{d}.
\]
Then $\electoralrule{A}(R)=\electoralrule{A\setminus\set{d}}(\omitcandidate{R}{d})$.
\end{definition}

\begin{corollary}\label{cor:smith-conditioned-characterization}
A family $F$ is Smith Random Ballot if and only if it satisfies voter anonymity, Smith-stable pairwise responsiveness, and Smith-never-top contraction.
\end{corollary}

\begin{proof}
Let $S\coloneqq\Smith{A}{R}$ and $d\in A\setminus S$. On withdrawing $d$, the set $S$ still dominates every remaining outsider. The Smith set of the reduced agenda is contained in $S$, since $S$ is dominant there. If it were a proper subset of $S$, it would also dominate $d$, contradicting the minimality of $S$. Thus $\Smith{A\setminus\set{d}}{\omitcandidate{R}{d}}=S$, and we can apply Smith-never-top contraction. Withdrawing the outsiders one by one, we obtain $\electoralrule{A}(R)=\electoralrule{S}(\restrictto{R}{S})$ (with zero probability assigned to the withdrawn candidates). In particular, $\restrictto{R}{S}$ is full-Smith.

We restrict $F$ to full-Smith profiles. If an adjacent transposition changes a voter's first choice from $x$ to $y$, the two transposed candidates are $x,y$, and Smith-stable pairwise responsiveness fixes all other probabilities. If her first choice is unchanged, responsiveness and normalization fix the entire lottery. Hence $F$ satisfies locality on the full-Smith domain. Moreover, a subordinate clone is never ranked first, so Smith-never-top contraction implies subordinate-clone contraction whenever both agendas are full-Smith. By \Cref{thm:residual-characterization}, we obtain, for every $x\in A$,
\[
 \electoralrule{A}(R)(x)=\SRB{A}{R}(x)=\frac{1}{n}\card[\big]{\setbuilder{i\in V}{\topc{R_i}{\Smith{A}{R}}=x}}.
\]
Conversely, anonymity and Smith-stable pairwise responsiveness are immediate from this formula. Under the hypotheses of Smith-never-top contraction, withdrawing $d$ does not change any voter's highest-ranked Smith candidate, and therefore does not affect the lottery.
\end{proof}

If we assume Smith efficiency, we need not strengthen the contraction condition. Nor need we require more of locality than that it hold when an adjacent transposition preserves the Smith set.

\begin{corollary}\label{cor:smith-locality-characterization}
Smith Random Ballot is the unique Smith-efficient electoral rule satisfying voter anonymity, subordinate-clone contraction, and locality of individual judgment whenever the Smith set is unchanged.
\end{corollary}

\begin{proof}
We fix a profile $R$ on $A$, and write $S\coloneqq\Smith{A}{R}$. Since outsiders have probability zero, locality allows us to move them on the ballots, provided we preserve $S$. We first move each outsider down past adjacent members of $S$ until every voter ranks all members of $S$ above every outsider. Each move reinforces a majority victory of a Smith candidate against an outsider, and leaves the Smith set unchanged. Locality fixes all but the two swapped candidates' probabilities. The outsider has zero probability at both endpoints, and normalization fixes the remaining coordinate. We then put the outsiders in one common order on every ballot. Their order affects neither the tournament on $S$ nor its dominance over the outsiders. As both candidates in each transposition have probability zero, locality again preserves the lottery. We write $D=A\setminus S$ for the outsiders, equipped with this common order.

We would like to apply \Cref{thm:residual-characterization} to the ballots restricted to $S$. But we have yet to show that withdrawing the outsiders leaves the lottery unchanged! We need not withdraw them. Instead we define a new electoral rule in which they are always present at the bottom of every ballot. We fix $D$ with this order, and for every finite nonempty agenda $B\subseteq X\setminus D$ and profile $P$ on $B$ we define
\[
 \residualrule{B}(P)\coloneqq \restrictto{\electoralrule{B\cup D}(\widehat P)}{B},
\]
where $\widehat P$ appends $D$ in its fixed order to each ballot. Since $B$ dominates $D$, the support of the lottery lies in $B$. Consequently $\residualrule{B}(P)$ is a lottery on $B$. It inherits anonymity from $F$ and, since appending $D$ does not separate adjacent candidates in $B$, it inherits subordinate-clone contraction as well. If the Smith set of $P$ is all of $B$, the Smith set of $\widehat P$ is precisely $B$. Hence we have locality between such profiles on $B$. Since $X\setminus D$ is infinite, we may apply \Cref{thm:residual-characterization} to the restriction of $G$ to profiles whose Smith set is the entire agenda, in particular to $P=\restrictto{R}{S}$.

Neither the lottery nor any ballot restricted to $S$ changed in the course of our rearrangements. Hence, for every $x\in A$,
\[
 \electoralrule{A}(R)(x)=\frac{1}{n}\card[\big]{\setbuilder{i\in V}{\topc{R_i}{S}=x}},
\]
as desired. Conversely, anonymity and Smith efficiency are immediate. If an adjacent transposition preserves the Smith set, it can change the candidate selected by that ballot only from one transposed candidate to the other, giving locality. By \hyperref[lem:tournamentfacts-cloning]{\Cref*{lem:tournamentfacts}\ref*{lem:tournamentfacts-cloning}}, deleting a subordinate clone does not affect the Smith membership of the remaining candidates. If the clone belongs to the Smith set, so does her unanimously superior counterpart. Thus no voter chooses the clone from the Smith set, and its withdrawal leaves the lottery unchanged.
\end{proof}

\subsection{Independence of the axioms}

\begin{proposition}\label{prop:char-independence}
The three hypotheses of \Cref{thm:residual-characterization} are independent, as are the three hypotheses of \Cref{cor:smith-conditioned-characterization}.
\end{proposition}

\begin{proof}
The same three examples establish independence for both characterizations. We write $\smithsupporters{A}{R}{x}\coloneqq\setbuilder{i\in V}{\topc{R_i}{\Smith{A}{R}}=x}$. We define each family on the entire domain of strict rankings, then restrict it to full-Smith profiles for the purposes of \Cref{thm:residual-characterization}.

\emph{Anonymity.} We assign strictly positive weights $\lambda_i$ to the voters, summing to one but not all equal, and give $x$ probability $\sum_{i\in \smithsupporters{A}{R}{x}}\lambda_i$. If a voter changes her ballot without changing the Smith set, only her weight can move, and if we delete a candidate whom no voter selects without otherwise changing the Smith set, no weight moves at all. Thus the rule satisfies Smith-stable pairwise responsiveness and Smith-never-top contraction, and hence locality and subordinate-clone contraction on full-Smith profiles. By \Cref{prop:char-cyclic-realization}, we can find a full-Smith profile at which two voters of unequal weight rank different candidates first (for instance, we may give each of $n$ candidates one first-place vote). Interchanging their ballots changes the lottery.

\emph{Locality and responsiveness.} We assign fixed positive weights $w_x$ to the candidates and give $x$ probability
\[
 \frac{w_x\card{\smithsupporters{A}{R}{x}}}{\sum_{y\in A}w_y\card{\smithsupporters{A}{R}{y}}}.
\]
The family is anonymous, and neither the numerator of a surviving candidate nor the denominator changes under Smith-never-top contraction. We therefore also have subordinate-clone contraction on full-Smith profiles.

We take a cyclic order of $n+1$ candidates in which $a$ immediately precedes $d$, and form the canonical profile with one vote for every candidate except $d$. On the ballot beginning at $a$, we interchange $a$ and $d$. Since all $n$ voters originally preferred $a$ to $d$, and $n-1\ge r+1$, the edge $a\to d$ survives. The other edges of the Hamiltonian cycle are unchanged, so the Smith set is still the entire agenda. Let $w_a=2$ and let all other candidate weights be one. For $z\notin\set{a,d}$, the probability of $z$ increases from $1/(n+1)$ to $1/n$, despite the fact that the changed ballot has passed from $a$ to $d$. Thus both locality and Smith-stable pairwise responsiveness fail.

\emph{Contraction.} We give each member of the Smith set equal probability, and all outsiders probability zero. The lottery is anonymous and depends only on the Smith set, so both locality on full-Smith profiles and Smith-stable pairwise responsiveness hold. We adjoin a subordinate clone to a nonsingleton full-Smith profile. The expanded agenda is its own Smith set, and the clone receives positive probability. But no voter ranks the clone first, and its deletion recovers the original full-Smith profile. Thus neither contraction axiom holds.
\end{proof}

\section{A behavioral characterization of Smith Random Ballot}
\label{app:behavioral}

In \Cref{app:axioms}, we took the Smith set for granted. Can we dispense with all reference to it in our axioms, and even derive majority rule in binary elections?

We return to the domain of \Cref{sec:properties}, with an infinite universe $X$ of candidates and one electorate of each odd size at least three. We write $V$ for the electorate under consideration and $n\coloneqq \card{V}$ for its size. An electoral rule $F=(\electoralrule{A})$ assigns a lottery on $A$ to each profile $R$ of complete strict rankings on each finite nonempty agenda $A\subseteq X$. The electorate is implicit in $R$. As in \Cref{app:axioms}, we write $\omitcandidate{R}{d}\coloneqq \restrictto{R}{A\setminus\set{d}}$ for the profile obtained by withdrawing $d$, and extend lotteries on smaller agendas by zero when comparing them.

For distinct $x,y\in A$, we write $x\binarybeats{R} y$ if $\electoralrule{\set{x,y}}(\restrictto{R}{\set{x,y}})(x)=1$. Thus we can associate to each profile $R$ a directed graph $\binarygraph{A}{R}$ on $A$ whose edges are the binary victories $x\binarybeats{R} y$. We write $x\binarybeats{T} y$ for an edge of $T$. For any nonempty $B\subseteq A$, the graph $\binarygraph{B}{\restrictto{R}{B}}$ is the restriction of $\binarygraph{A}{R}$ to $B$. If every binary election has a certain winner, then $\binarygraph{A}{R}$ is a tournament. A nonempty subset of a tournament is \emph{dominant} if each of its members defeats every outsider. Its smallest dominant set, the \emph{top cycle}, is the strongly connected component that defeats every other component. When binary elections follow majority rule, this is the Smith set.

For each finite nonempty agenda $A\subseteq X$ and each graph $T$ realized as $\binarygraph{A}{R}$ on $A$ at some odd electorate size, we define the set of collectively possible winners by
\begin{equation}\label{eq:collectively-possible}
 \possiblewinners{A}{T}\coloneqq \bigcup_{\substack{n\ge3\\ n\text{ odd}}}\ \bigcup_{\substack{R\text{ on }A,\ \card{V}=n\\ \binarygraph{A}{R}=T}}\supp{\electoralrule{A}(R)}.
\end{equation}
In other words, we regard a candidate as collectively possible if she receives positive probability in some profile with the given binary judgments, irrespective of the size of the electorate. We need not assume any consistency of the lotteries across electorate sizes. We will see in \Cref{subsec:fixed-electorate} why it matters that we allow $n$ to vary in \eqref{eq:collectively-possible}.

We impose the following axioms at every applicable size and agenda.
\begin{enumerate}[label=\textbf{(A\arabic*)},ref=(A\arabic*),leftmargin=*]
\item \label{ax:behavioral-anonymity} \textbf{Voter anonymity.} Permuting the voters leaves the lottery unchanged.
\item \label{ax:behavioral-binary-resoluteness} \textbf{Binary resoluteness.} On every two-candidate agenda, one candidate receives probability one.
\item \label{ax:behavioral-binary-monotonicity} \textbf{Binary monotonicity.} If $x$ wins a binary election with certainty, changing one ballot from $y\succ x$ to $x\succ y$ preserves that outcome.
\item \label{ax:behavioral-binary-dominance} \textbf{Binary dominance consistency.} If $x\in A$ and $x\binarybeats{R} y$ for every $y\in A\setminus\set{x}$, then $\electoralrule{A}(R)(x)=1$.
\item \label{ax:behavioral-majority-exclusion} \textbf{Contraction-based majority exclusion.} For $\card{A}\ge2$ and $d\in A$, if, for each $e\in A\setminus\set{d}$ and each $x\in\supp{\electoralrule{A\setminus\set{e}}(\omitcandidate{R}{e})}$, we have $x\binarybeats{R} d$, then $\electoralrule{A}(R)(d)=0$.
\item \label{ax:behavioral-collective-exclusion} \textbf{Justification of collective exclusion.} If $x\in \possiblewinners{A}{T}$ and $y\binarybeats{T} x$, then $y\in \possiblewinners{A}{T}$.
\item \label{ax:behavioral-locality} \textbf{Locality of individual judgment.} Suppose $R'$ is obtained from $R$ by interchanging adjacent candidates $x,y$ on one ballot. If $\possiblewinners{A}{\binarygraph{A}{R}}=\possiblewinners{A}{\binarygraph{A}{R'}}$, then $\electoralrule{A}(R')(z)=\electoralrule{A}(R)(z)$ for all $z\in A\setminus\set{x,y}$.
\item \label{ax:behavioral-clone-contraction} \textbf{Subordinate-clone contraction.} If every voter ranks $x$ immediately above $d$, then $\electoralrule{A}(R)=\electoralrule{A\setminus\set{d}}(\omitcandidate{R}{d})$.
\end{enumerate}
In \Cref{ax:behavioral-clone-contraction}, we allow the withdrawal of a subordinate clone even when she belongs to the Smith set. We have also made no assumption of candidate neutrality, even on binary agendas.

The first three axioms occur in the odd-electorate, strict-ranking version of May's characterization of majority rule \cite{May1952,Zwicker2016}. As discussed in \Cref{sec:properties}, the conditions governing collective exclusion are adapted from Ehlers and Sprumont \cite[Theorem~1]{EhlersSprumont2008}. In particular, their weak contraction consistency, applied to lottery supports, implies \Cref{ax:behavioral-majority-exclusion}, and their weakened WARP, applied to collectively possible sets, is equivalent to \Cref{ax:behavioral-collective-exclusion} when binary elections are resolute. The last two axioms extend the locality and clone contraction conditions of \Cref{app:axioms} to our present domain.

We first determine the collectively possible candidates from the binary judgments, without yet knowing how the binary elections are decided. We then show that the quotas for those elections cannot favor one candidate over another. Once we have recovered majority rule, we will be in a position to invoke \Cref{thm:residual-characterization}.

\subsection{Binary judgments and collective possibility}
\begin{lemma}\label{lem:quota}
Under \Crefrange{ax:behavioral-anonymity}{ax:behavioral-binary-monotonicity} and \Cref{ax:behavioral-clone-contraction}, for each fixed $n$ and each ordered pair of distinct candidates $x,y\in X$ there is a quota $\quota{x}{y}\in\set{1,\ldots,n}$ such that $x$ defeats $y$ precisely when at least $\quota{x}{y}$ voters prefer $x$ to $y$. Moreover, $\quota{x}{y}+\quota{y}{x}=n+1$.
\end{lemma}

\begin{proof}
By anonymity, the outcome depends only on how many voters prefer $x$ to $y$. By monotonicity, if $k$ votes suffice for $x$ to win, so does any greater number. Subordinate-clone contraction on the binary agenda implies that $n$ votes suffice and zero do not. Let $\quota{x}{y}$ be the least sufficient number. By resoluteness, $y$ wins precisely when fewer than $\quota{x}{y}$ voters prefer $x$, i.e. when at least $n+1-\quota{x}{y}$ prefer $y$. Thus $\quota{y}{x}=n+1-\quota{x}{y}$.
\end{proof}

\begin{lemma}\label{lem:boundary}
Assume \Cref{ax:behavioral-binary-resoluteness} and \Crefrange{ax:behavioral-binary-dominance}{ax:behavioral-collective-exclusion}. For every realized tournament $T$, $\possiblewinners{A}{T}$ is its top cycle. In particular, the support of the lottery at each profile is contained in the top cycle of its binary judgments.
\end{lemma}

\begin{proof}
We first prove the assertion about support by induction on $\card{A}$, for each electorate. If the top cycle $S$ is a singleton, its member wins by \Cref{ax:behavioral-binary-dominance}. Otherwise, let $d\notin S$. For every $e\in A\setminus\set{d}$, the nonempty set $S\setminus\set{e}$ dominates its complement in the reduced tournament. The reduced top cycle is therefore contained in $S\setminus\set{e}$. By induction, every candidate with positive probability on the reduced agenda defeats $d$. Axiom \Cref{ax:behavioral-majority-exclusion} excludes $d$ on the full agenda. On a singleton agenda the assertion is immediate.

The support assertion at all electorate sizes gives $\possiblewinners{A}{T}\subseteq S$. By \Cref{ax:behavioral-collective-exclusion}, nobody outside $\possiblewinners{A}{T}$ can defeat any member of it. Thus $\possiblewinners{A}{T}$ is a nonempty dominant set, so $S\subseteq \possiblewinners{A}{T}$.
\end{proof}

Thus the binary judgments already determine the set of collectively possible winners, although we do not yet know what those judgments are. In particular, if the binary tournaments before and after an adjacent transposition are both strongly connected, \Cref{ax:behavioral-locality} permits probability to pass only between the two transposed candidates.

\subsection{Deriving Smith Random Ballot}

We fix an electorate $V$ of size $n=2r+1$. We wish to show that every quota is $r+1$. We will construct two profiles at which clone contraction determines different probabilities for a candidate. If we can pass from one profile to the other without moving that candidate on any ballot or changing the set of collectively possible candidates, we contradict locality.

\begin{lemma}\label{lem:obstruction}
There cannot be four distinct candidates $h,a,z,b$ satisfying
\[
 \quota{a}{b}<\quota{a}{h}\quad\text{and}\quad \quota{a}{z}<\quota{b}{z}.
\]
\end{lemma}

\begin{proof}

Suppose otherwise. We choose $k$ and $\ell$ with $\quota{a}{b}\le k<\quota{a}{h}$ and $\quota{a}{z}\le\ell<\quota{b}{z}$. We consider a profile in which $k$ voters rank $a\succ b\succ h$ and the remaining $n-k$ rank $b\succ h\succ a$. We insert $z$ below this block on any $\ell$ ballots and above it on the others. We withdraw $h$, a subordinate clone of $b$. By our choice of $k$ and $\ell$, $a$ defeats both remaining opponents. Hence $a$ has probability one on the reduced agenda by \Cref{ax:behavioral-binary-dominance}, and on the original agenda by \Cref{ax:behavioral-clone-contraction}. In particular, $z$ has probability zero.

We now move $a$ to the bottom of the block on each of the $k$ ballots on which she tops it, one adjacent transposition at a time. Throughout this process the directed cycle
\[
 h\longrightarrow a\longrightarrow z\longrightarrow b\longrightarrow h
\]
persists. Initially $h$ defeats $a$ because $k<\quota{a}{h}$, and moving $a$ down only strengthens this victory. Since $\quota{a}{z}\le\ell<\quota{b}{z}$, $a$ defeats $z$ and $z$ defeats $b$, and neither comparison changes. Finally, $b$ defeats $h$ unanimously. By \Cref{lem:boundary}, we can apply \Cref{ax:behavioral-locality} at each step, and since we never interchange $z$ with another candidate, she still has probability zero. But every voter now ranks $b\succ h\succ a$ consecutively. We may withdraw $h$ and then $a$, by two applications of \Cref{ax:behavioral-clone-contraction}. In the remaining binary election, $z$ wins with certainty because $\ell<\quota{b}{z}$. Thus $z$ has both probability zero and probability one, a contradiction.
\end{proof}

\begin{lemma}\label{lem:neutralset}
There is an infinite subset $H\subseteq X$ such that $\quota{a}{b}=r+1$ for all distinct $a,b\in H$.
\end{lemma}

\begin{proof}
We enumerate a countably infinite subset of $X$ and color each unordered pair by the quota of the earlier candidate against the later candidate. As there are at most $n$ colors, the infinite Ramsey theorem \cite[Theorem~A, p.~264]{Ramsey1930} furnishes an infinite subset $H$ on which all pairs have the same color $q$. By \Cref{lem:quota}, for two candidates in $H$ the quota in the reverse direction is $n+1-q$. Suppose $q\ne r+1$. We choose four members of $H$ and name them $h,a,z,b$ in increasing order of enumeration if $q<r+1$, and in decreasing order otherwise. The quota of each against every subsequent candidate in this list is the smaller of $q$ and $n+1-q$. In particular,
\[
 \quota{a}{b}=\quota{a}{z}<\quota{a}{h}=\quota{b}{z},
\]
 contrary to \Cref{lem:obstruction}. Thus $q=r+1$.
\end{proof}

We have obtained an infinite subset on which majority rule prevails. Given any such subset $H$, we may apply \Cref{thm:residual-characterization} to the restriction of $F$ to full-Smith profiles on finite subagendas of $H$. Anonymity and clone contraction are inherited, and since the binary judgments on $H$ are majority judgments, \Cref{lem:boundary} gives locality on these profiles. Thus on any such profile the lottery is an ordinary random ballot. We use this fact to show that no candidate outside $H$ can enjoy a lower quota against one of its members.

\begin{lemma}\label{lem:nofavor}
If $H$ is an infinite subset with majority quotas, no candidate $p\notin H$ has $\quota{p}{a}\le r$ for any $a\in H$.
\end{lemma}

\begin{proof}
Suppose $\quota{p}{a}\le r$. We choose distinct $b,z\in H\setminus\set{a}$. We consider the profile
\[
\begin{array}{c|l}
 r&a\succ z\succ b\succ p\\
 1&a\succ b\succ p\succ z\\
 r&z\succ b\succ p\succ a
\end{array}
\]
where the left column gives the number of voters with each ranking. On withdrawing the subordinate clone $p$, we find that $a$ is the Condorcet winner, so by \Cref{ax:behavioral-binary-dominance} and \Cref{ax:behavioral-clone-contraction}, $z$ has probability zero. We now change the middle ballot by two adjacent transpositions:
\[
 a\succ b\succ p\succ z\ \longmapsto\ b\succ a\succ p\succ z\ \longmapsto\ b\succ p\succ a\succ z.
\]
Throughout, the binary tournament contains the directed cycle $p\to a\to z\to b\to p$. The first edge follows from $\quota{p}{a}\le r$, the middle two from majority rule on $H$, and the last from unanimity. As in the proof of \Cref{lem:obstruction}, \Cref{ax:behavioral-locality} implies that the probability of $z$ is unchanged.

But $p$ is once again a subordinate clone of $b$, and when we withdraw her we obtain a majority cycle on $\set{a,b,z}$ in which $r$ voters rank $z$ first. By the residual characterization on $H$, the reduced lottery assigns $z$ probability $r/n>0$, contrary to \Cref{ax:behavioral-clone-contraction}.
\end{proof}

\begin{proposition}\label{prop:neutral}
Under the eight axioms, every binary election is decided by simple majority rule.
\end{proposition}

\begin{proof}
We choose $H$ as in \Cref{lem:neutralset}. For $p\notin H$, \Cref{lem:nofavor} gives $\quota{p}{a}\ge r+1$ for every $a\in H$. If strict inequality holds against two distinct $a,z\in H$, we take $h\in H\setminus\set{a,z}$ and put $b=p$ in \Cref{lem:obstruction}. The complementary quota identity yields $\quota{a}{p}<\quota{a}{h}$, while $\quota{a}{z}<\quota{p}{z}$, a contradiction. If strict inequality holds against just one $a\in H$, we replace $a$ by $p$ in $H$. The resulting infinite set also has majority quotas, but $\quota{a}{p}\le r$, contrary to \Cref{lem:nofavor} for this new set. Thus every candidate has majority quotas against every member of $H$.

For any distinct $x,y\notin H$, the subuniverse $H\cup\set{y}$ has majority quotas. By \Cref{lem:nofavor}, $\quota{x}{y}\ge r+1$. Interchanging their roles gives $\quota{y}{x}\ge r+1$, so the complementary quota identity makes both equal to $r+1$. As $n$ was arbitrary, the claim holds at every electorate size.
\end{proof}

We have now shown, by \Cref{lem:boundary,prop:neutral}, that the collectively possible set is $S=\Smith{A}{R}$ at each profile $R$ on $A$. Thus the rule is Smith-efficient, and \Cref{ax:behavioral-locality} gives locality whenever the Smith set is unchanged. Since we have also assumed anonymity and subordinate-clone contraction, \Cref{cor:smith-locality-characterization} gives Smith Random Ballot.

\subsection{Necessity of the axioms}

We record two elementary tournament facts used here and in the independence proof.

\begin{lemma}\label{lem:tournamentfacts}
Let $T$ be a tournament on $A$, and let $S$ be its top cycle.
\begin{enumerate}[label=(\roman*),ref=(\roman*)]
\item\label{lem:tournamentfacts-deletion} If $x\in S$ and $\card{A}\ge2$, there is an opponent $e$ whose deletion leaves $x$ in the reduced top cycle. The reduced top cycle is contained in $S$ whenever some member of $S$ remains.
\item\label{lem:tournamentfacts-cloning} Suppose we adjoin a vertex $d$ with the same edges as $a\in A$ against every vertex of $A\setminus\set{a}$, and with $a\to d$. In the expanded tournament, if $a$ lies in a nonsingleton strongly connected component, $d$ joins that component. If $a$ lies in a singleton component, $d$ forms a new singleton component immediately below it in the dominance order. All other original components and their order are unchanged.
\end{enumerate}
\end{lemma}

\begin{proof}
For \ref{lem:tournamentfacts-deletion}, $x$ reaches every vertex. We take a directed spanning tree rooted at $x$ and delete a leaf other than $x$. The remaining tree witnesses the same reachability property. If $S$ still has a member, its remaining members dominate every remaining outsider.

For \ref{lem:tournamentfacts-cloning}, if the component containing $a$ is nonsingleton, $a$ has an incoming and outgoing edge within the component, and $d$ inherits both, so $d$ belongs to the same component. If the component is a singleton, all vertices of preceding components defeat both $a,d$, and both defeat all subsequent components. The edge $a\to d$ orders their singleton components. In both cases no original reachability relation between distinct components changes.
\end{proof}

\begin{lemma}\label{lem:mcgarvey}
For every finite tournament $T$ and any prescribed strict ballot $p$ on its vertices, there is an odd electorate of at least three voters realizing $T$ by simple majority and containing $p$. We may prescribe each majority margin to be exactly one in its desired direction.
\end{lemma}

\begin{proof}
We begin with $p$. For each edge $x\to y$ whose current margin is $-1$, we add the two ballots $x\succ y\succ L$ and $L^{\mathrm{rev}}\succ x\succ y$, where $L$ is any order of the remaining candidates. They increase that margin by two and cancel on every other pair. All final margins are one in the desired directions. If necessary, we append a ballot and its reverse to reach at least three voters. The size remains odd. This is McGarvey's construction \cite{McGarvey1953}, beginning with the prescribed ballot.
\end{proof}

For SRB, anonymity, binary resoluteness, binary monotonicity and binary dominance consistency are immediate. For \Cref{ax:behavioral-majority-exclusion}, suppose $\card{A}\ge2$ and $x$ receives positive probability. A voter ranks $x$ highest in the top cycle. By \hyperref[lem:tournamentfacts-deletion]{\Cref*{lem:tournamentfacts}\ref*{lem:tournamentfacts-deletion}}, some opponent can be withdrawn leaving $x$ in a reduced top cycle contained in the original one. That voter still selects $x$, so we have found an opponent whose withdrawal leaves $x$ in the support of the lottery. This is weak contraction consistency on lottery supports, which implies \Cref{ax:behavioral-majority-exclusion} since $x$ does not defeat herself.

For \Cref{ax:behavioral-collective-exclusion}, \Cref{lem:mcgarvey} gives, for each member of the top cycle of $T$, a realization containing a ballot topped by that candidate. Thus $\possiblewinners{A}{T}$ is exactly the top cycle, which is closed upward under binary victories. For \Cref{ax:behavioral-locality}, holding $\possiblewinners{A}{T}$ fixed holds the Smith set fixed. An adjacent swap on one ballot can change its highest-ranked Smith member only if both swapped candidates belong to that set; only their probabilities can change. Finally, a subordinate clone has the same majority comparisons as her superior against every third candidate, and loses to her superior. By \hyperref[lem:tournamentfacts-cloning]{\Cref*{lem:tournamentfacts}\ref*{lem:tournamentfacts-cloning}}, deleting the clone never changes the top-cycle membership of the remaining candidates. When the clone belongs to the top cycle, so does her unanimously superior counterpart, so no voter selects the clone. This proves \Cref{ax:behavioral-clone-contraction} and completes necessity.

\subsection{Independence of the axioms}
To establish independence we will vary both the set of candidates from which a ballot may elect the winner and the manner in which we draw the ballot. In most of our examples the former set depends only on the binary judgments, so a single observation will spare us some work in verifying locality. Without \Cref{ax:behavioral-binary-resoluteness} the binary graph need not be a tournament.

\begin{lemma}\label{lem:screened}
Suppose a rule selects a nonempty set $\eligiblecandidates{A}{T}$ depending only on its binary graph, and elects the highest-ranked member of $\eligiblecandidates{A}{T}$ on a uniformly chosen ballot (or with fixed strictly positive voter weights). Then $\possiblewinners{A}{T}\subseteq \eligiblecandidates{A}{T}$, and the rule at each profile is unchanged if $\eligiblecandidates{A}{T}$ is replaced by $\possiblewinners{A}{T}$. In particular it satisfies \Cref{ax:behavioral-locality}. If the binary graphs are majority tournaments, and the prescribed-ballot realization of \Cref{lem:mcgarvey} applies, $\possiblewinners{A}{T}=\eligiblecandidates{A}{T}$.
\end{lemma}

\begin{proof}
Every candidate selected by any voter at a profile has positive probability there, hence belongs to $\possiblewinners{A}{T}$. Thus each voter's favorite in $\eligiblecandidates{A}{T}$ is also her favorite in $\possiblewinners{A}{T}$. When $\possiblewinners{A}{T}$ is fixed, interchanging adjacent candidates on one ballot can change that voter's choice only from one of them to the other. To obtain the final equality, for any $x\in \eligiblecandidates{A}{T}$ we choose a realization containing a ballot topped by $x$.
\end{proof}

\emph{Voter anonymity.} For each electorate size, we modify SRB by assigning the voters fixed positive weights summing to one, not all equal, and drawing a ballot in proportion to these weights. As every voter still has positive probability of being drawn, the lottery has the same support as SRB, so \Crefrange{ax:behavioral-binary-resoluteness}{ax:behavioral-collective-exclusion} hold. By \Cref{lem:screened}, \Cref{ax:behavioral-locality} holds as well. The argument for \Cref{ax:behavioral-clone-contraction} preserves the candidate selected on each ballot, irrespective of the weights. At $n=3$, we take the three cyclic ballots
\[
 a\succ b\succ c,\qquad b\succ c\succ a,\qquad c\succ a\succ b.
\]
Each candidate receives the weight of her respective voter. Exchanging voters with unequal weights changes the lottery. Thus precisely \Cref{ax:behavioral-anonymity} fails.

\emph{Binary resoluteness.} We use ordinary random ballot. As one candidate defeats another with certainty precisely when every voter prefers her, $\binarygraph{A}{R}$ is a strict partial order. Its collectively possible winners are exactly its maximal elements: a nonmaximal element cannot top a ballot, while any maximal element can top some linear extension. To realize the same partial order with that ballot included, we add linear extensions witnessing both orientations of every incomparable pair, and repeat a ballot if needed to make the electorate odd and of size at least three. The intersection of those rankings is exactly the given order. \Cref{ax:behavioral-collective-exclusion} holds because a maximal element has no certain defeater.

Anonymity and binary monotonicity are immediate. If $x$ defeats every opponent with certainty, every voter ranks $x$ first, proving \Cref{ax:behavioral-binary-dominance}. A voter ranking $d$ first keeps $d$ first upon every opponent's withdrawal, giving \Cref{ax:behavioral-majority-exclusion}. An adjacent swap affects only the swapped candidates' possible top positions, proving \Cref{ax:behavioral-locality}, even without its proviso. Subordinate clones are never first and their withdrawal does not change any first choice, proving \Cref{ax:behavioral-clone-contraction}. A nonunanimous binary election gives positive probability to both candidates, violating \Cref{ax:behavioral-binary-resoluteness}.

\emph{Binary monotonicity.} We decide a binary election by the minority, except when the voters are unanimous, in which case we elect their common favorite. On an arbitrary agenda, we draw a ballot uniformly and elect its highest-ranked member of the top cycle of these binary judgments. On a binary agenda the top cycle consists of the single candidate prescribed by our binary rule.

The construction is anonymous, resolute in binary elections and satisfies binary dominance. The proof of \Cref{ax:behavioral-majority-exclusion} for SRB uses only tournament structure and therefore applies. Subordinate clones have the same binary comparisons against all third candidates, and the superior wins their unanimous contest. Thus the clone argument in \hyperref[lem:tournamentfacts-cloning]{\Cref*{lem:tournamentfacts}\ref*{lem:tournamentfacts-cloning}} applies as well. To realize an arbitrary tournament of these binary judgments with a prescribed ballot, we use \Cref{lem:mcgarvey} for the reverse tournament, with all ordinary majority margins exactly one. At an odd size at least three these contests are all nonunanimous, so the minority judgments realize the desired tournament. It follows that $\possiblewinners{A}{T}$ is the top cycle, proving \Cref{ax:behavioral-collective-exclusion}; \Cref{ax:behavioral-locality} follows from \Cref{lem:screened}. On a three-voter binary agenda, a candidate favored by one voter wins, but loses if a second voter changes her ballot in that candidate's favor. This violates \Cref{ax:behavioral-binary-monotonicity}.

\emph{Binary dominance consistency.} We permit a random ballot to elect candidates from a larger portion of the tournament. We write $C_1,\ldots,C_t$ for the strongly connected components of the majority tournament, in dominance order. If some component is nonsingleton, let $j$ be the least index of such a component, and set $E=C_1\cup\cdots\cup C_j$. Otherwise we set $E=C_1$. We draw a random ballot restricted to $E$. On a binary agenda the tournament is transitive and $E$ consists of the majority winner alone, giving \Cref{ax:behavioral-binary-resoluteness} and \Cref{ax:behavioral-binary-monotonicity}. Anonymity holds, and \Cref{lem:screened} gives \Cref{ax:behavioral-locality} and $\possiblewinners{A}{T}=E$. Since $E$ is dominant, \Cref{ax:behavioral-collective-exclusion} holds.

For \Cref{ax:behavioral-clone-contraction}, by \hyperref[lem:tournamentfacts-cloning]{\Cref*{lem:tournamentfacts}\ref*{lem:tournamentfacts-cloning}}, if there was a nonsingleton component before the insertion, the same original candidates lie in or precede the first such component after insertion. If there was none, the same candidate forms the first singleton component. Hence precisely the same original candidates belong to $E$, and if the clone belongs to $E$, so does her superior. Each ballot therefore selects the same candidate as before.

For \Cref{ax:behavioral-majority-exclusion}, we show that any voter who selects $x$ on an agenda of at least two candidates still selects her upon some opponent's withdrawal. If there is a candidate outside $E$, we delete one; the components defining $E$ are unchanged. Otherwise $E=A$. If the tournament has a singleton component preceding its first nonsingleton component, we may withdraw any such singleton other than $x$. If the only preceding singleton is $\set{x}$, we may instead withdraw any candidate from the nonsingleton component. Then $x$ remains the Condorcet winner, and the reduced $E$ contains $x$. Finally, if the whole tournament is strongly connected, \hyperref[lem:tournamentfacts-deletion]{\Cref*{lem:tournamentfacts}\ref*{lem:tournamentfacts-deletion}} furnishes a candidate whose withdrawal leaves $x$ in the reduced top cycle, hence in the reduced $E$. In all these cases, the reduced selected set contains $x$ and is a subset of the original $E$ (which was all of $A$), so the same voter selects $x$. The remaining case of a transitive tournament with $E=A$ has just one candidate and is outside the domain of \Cref{ax:behavioral-majority-exclusion}. Hence \Cref{ax:behavioral-majority-exclusion} holds.

For a violation of \Cref{ax:behavioral-binary-dominance}, we take the three ballots
\[
 a\succ x\succ b\succ c,\qquad x\succ b\succ c\succ a,\qquad x\succ c\succ a\succ b.
\]
Candidate $x$ defeats all opponents, but $a,b,c$ form a cycle below her. All four candidates belong to $E$, and our rule assigns $a$ probability $1/3$.

\emph{Contraction-based majority exclusion.} If there is a Condorcet winner $x$, we set $E=\set{x}$; otherwise we set $E=A$. We draw a random ballot restricted to $E$. Thus the mere absence of a Condorcet winner suffices to restore ordinary random ballot. Anonymity, binary resoluteness, monotonicity and binary dominance follow. By \Cref{lem:screened}, $\possiblewinners{A}{T}=E$, giving \Cref{ax:behavioral-collective-exclusion} because $E$ is dominant, and giving \Cref{ax:behavioral-locality}. Inserting a subordinate clone cannot create or destroy a Condorcet winner among the original candidates: the clone inherits its superior's comparisons and loses to that superior. The clone cannot itself be the Condorcet winner. When there is no winner, the clone is never selected by random ballot. Thus \Cref{ax:behavioral-clone-contraction} holds.

We take the three ballots
\[
 d\succ a\succ b\succ c,\qquad b\succ c\succ a\succ d,\qquad c\succ a\succ b\succ d.
\]
The candidates $a,b,c$ cycle and each defeats $d$. Withdrawing any of them creates a Condorcet winner who defeats $d$. But $d$ has probability $1/3$ on the full agenda, violating \Cref{ax:behavioral-majority-exclusion}.

\emph{Justification of collective exclusion.} In this example we draw a random ballot restricted to the uncovered set $U$ of the majority tournament. We say that $x$ \emph{covers} $y$ if $x$ defeats $y$ and every candidate that $y$ defeats, and let $U$ consist of the candidates that nobody covers. As covering is a strict transitive relation, $U$ is nonempty and every candidate outside $U$ is covered by some member of $U$. Binary resoluteness and monotonicity follow from majority rule in binary contests; a Condorcet winner covers everyone else, giving \Cref{ax:behavioral-binary-dominance}. Anonymity holds and \Cref{lem:screened} gives \Cref{ax:behavioral-locality} and $\possiblewinners{A}{T}=U$.

For \Cref{ax:behavioral-clone-contraction}, we insert a subordinate clone $d$ below $a$. Since $a$ covers $d$, the clone cannot be elected, nor can she cover a candidate that $a$ does not cover. We claim that the covering relation between original candidates is unchanged. Certainly a new candidate cannot make an old non-cover into a cover. If $x$ covered $y$ before the insertion and $y$ defeats $d$, then either $y=a$ or $y$ defeats $a$. In the former case $x$ defeats $a$; in the latter $x$ also defeats $a$, by the covering relation. In every case $x$ defeats $d$. Thus the old covers persist, and $U$ is unchanged by the insertion.

To prove \Cref{ax:behavioral-majority-exclusion}, we need to find an opponent whom we may withdraw without forcing all the remaining winners to defeat $x$, whenever $x$ has positive probability. Suppose some voter ranks $x$ highest in $U$, and $\card{A}\ge2$. If $x$ is the Condorcet winner, she remains so upon withdrawing any opponent. Otherwise we claim that we can withdraw any candidate $y$ defeating $x$ and $x$ will remain uncovered. Indeed, for each remaining candidate $z$ defeating $x$, there was a candidate $w$ whom $x$ defeated and $z$ did not; necessarily $w\ne y$, since $y$ defeats $x$. Hence $z$ still does not cover $x$. Now suppose some candidate $y$ who defeats $x$ is covered. We withdraw $y$. Every remaining covered candidate retains an uncovered cover, since that cover was not $y$ and covering persists under deletion. Thus the new uncovered set is contained in $U$ and still contains $x$, so the voter continues to select $x$.

If instead every candidate who defeats $x$ is uncovered, we withdraw any one of them. The voter either still selects $x$ or selects a newly uncovered candidate. No such candidate defeats $x$, by hypothesis. In each case the reduced lottery gives positive probability to a candidate who does not defeat $x$, as required by the contrapositive of \Cref{ax:behavioral-majority-exclusion}.

For failure of \Cref{ax:behavioral-collective-exclusion}, we take the three ballots
\[
 a\succ b\succ c\succ d,\qquad b\succ c\succ d\succ a,\qquad d\succ c\succ a\succ b.
\]
The majority edges are $a\to b$, $b\to c$, $b\to d$, $c\to a$, $c\to d$, $d\to a$. The uncovered set is $\set{a,b,c}$: $c$ covers $d$, and the three remaining candidates form a cycle with no other cover of any of them. Nevertheless $d$ defeats $a$. Thus $a\in \possiblewinners{A}{T}$ and $d\notin \possiblewinners{A}{T}$ violate \Cref{ax:behavioral-collective-exclusion}.

\emph{Locality of individual judgment.} We can favor some candidates over others in the lottery without affecting its support. We fix strictly positive candidate weights $w_x$ on $X$. For a profile with Smith set $S$, we write $k_x$ for the number of voters ranking $x$ highest in $S$, and assign $x\in S$ probability
\[
 \frac{w_x k_x}{\sum_{y\in S}w_y k_y},
\]
and give outsiders zero. The support is exactly that of SRB, proving \Cref{ax:behavioral-majority-exclusion} and \Cref{ax:behavioral-collective-exclusion} by the same arguments; binary properties and anonymity are immediate. Subordinate-clone contraction preserves each voter's selected candidate and hence both numerator and denominator, giving \Cref{ax:behavioral-clone-contraction}.

We take the three ballots
\[
\begin{array}{c|l}
1&a\succ b\succ c\succ d\succ e\\
2&c\succ d\succ e\succ a\succ b\\
3&e\succ a\succ b\succ c\succ d
\end{array}
\]
and change the first to $b\succ a\succ c\succ d\succ e$. Both majority tournaments contain the cycle $a\to b\to c\to d\to e\to a$: the only reversed individual comparison is $a,b$, which still has two supporters of $a\to b$. We give $b$ weight two and all other candidates weight one. The probability of $c$ changes from $1/3$ to $1/4$, although the collectively possible set is the entire agenda at both endpoints and the swap does not involve $c$. This violates \Cref{ax:behavioral-locality}.

\emph{Subordinate-clone contraction.} Finally, we take the uniform lottery on the Smith set, irrespective of the voters' rankings within that set. This is anonymous and satisfies all the binary conditions. For \Cref{ax:behavioral-majority-exclusion}, any candidate in the Smith set remains in some reduced Smith set by \hyperref[lem:tournamentfacts-deletion]{\Cref*{lem:tournamentfacts}\ref*{lem:tournamentfacts-deletion}}, so weak contraction consistency holds. For \Cref{ax:behavioral-collective-exclusion}, $\possiblewinners{A}{T}$ is exactly the Smith set (all its members already have positive probability in any realization); locality holds because keeping this set fixed keeps the whole lottery fixed. To violate \Cref{ax:behavioral-clone-contraction}, we take the three cyclic ballots
\[
 a\succ b\succ c,\qquad b\succ c\succ a,\qquad c\succ a\succ b,
\]
and insert $d$ immediately below $a$ in each. The expanded tournament is strongly connected, so $d$ receives probability $1/4$ even though she is a subordinate clone. Her deletion does not preserve the lottery.

This completes the proof of \Cref{thm:behavioral-characterization}.

\subsection{Why collective possibility ranges over electorate sizes}\label{subsec:fixed-electorate}
Why did we take the union in \eqref{eq:collectively-possible} over all odd electorate sizes? We invoked \Cref{lem:mcgarvey} to show that each member of the Smith set is a collectively possible winner. If we fix the size of the electorate, need every member of the Smith set top a ballot in some realization of the given majority tournament? The following example answers this question in the negative.

\begin{proposition}\label{prop:fixed-electorate-obstruction}
There is a strongly connected ten-candidate tournament realizable by three voters in which candidate $0$ cannot top any ballot in any three-voter realization.
\end{proposition}

\begin{proof}
We use the majority tournament of the three rankings
\[
\begin{array}{c|l}
1&9\succ 2\succ 6\succ 7\succ 1\succ 4\succ 5\succ 3\succ 0\succ 8\\
2&5\succ 1\succ 8\succ 0\succ 6\succ 4\succ 9\succ 7\succ 3\succ 2\\
3&7\succ 4\succ 3\succ 8\succ 2\succ 5\succ 0\succ 9\succ 6\succ 1.
\end{array}
\]
The edges $0\to6,0\to9,6\to1,6\to3,6\to4,6\to7,9\to2,7\to5,7\to8$ give a directed spanning tree rooted at $0$. Every candidate other than $6,9$ defeats $0$, while $6\to1\to0$ and $9\to1\to0$. Thus the tournament is strongly connected.

Suppose it had a realization with voter 1 ranking $0$ first. For each edge $i\to j$ in a directed triangle, we write $\dissenter{i}{j}$ for its unique dissenting voter. In a three-voter directed triangle, each voter must dissent on at least one edge, and each edge admits at most one dissenter. Thus each of the three voters dissents on precisely one edge. In other words, coloring the edges of each directed triangle by their dissenting voters gives three distinct colors. If we know that two edges of one triangle have the same respective colors as two edges of another, their remaining edges have the same color as well. In particular, any edge into $0$ that occurs in a directed triangle has dissenter 1.

Listing the vertices of each directed triangle in cyclic order, we see that the triangles $(0,6,j)$ for $j\in\set{3,4,7}$ give $\dissenter{6}{3}=\dissenter{6}{4}=\dissenter{6}{7}=u$; the triangles $(0,9,j)$ for $j\in\set{1,2,7}$ give $\dissenter{9}{1}=\dissenter{9}{2}=\dissenter{9}{7}=v$. As voter 1 dissents on the edges into $0$, we have $u,v\in\set{2,3}$.

Using the equalities just obtained, we compare $(4,2,6)$ with $(3,2,6)$, $(4,5,6)$ with $(5,6,7)$, and $(7,5,9)$ with $(2,5,9)$. The first two pairs of triangles each share one edge and have the color $u$ on another edge, and the third pair shares one edge and has the color $v$ on another. Thus
\[
 \alpha\coloneqq\dissenter{4}{2}=\dissenter{3}{2},\qquad
 \beta\coloneqq\dissenter{4}{5}=\dissenter{7}{5}=\dissenter{2}{5}.
\]
The triangles $(3,2,5)$, $(1,4,5)$ and $(2,1,4)$ show that $\alpha,\beta,\dissenter{1}{4}$ are pairwise distinct and $\dissenter{2}{1}=\beta$.

Suppose first that $u=v$. Then $(4,2,6)$ excludes $u$ as a value of $\alpha$, $(2,5,9)$ excludes it as a value of $\beta$, and $(1,4,9)$ excludes it as a value of $\dissenter{1}{4}$. Three distinct values cannot be drawn from the remaining two voters.

Suppose instead that $u\ne v$. Then the triangles $(5,6,7)$ and $(7,5,9)$ show that $\dissenter{7}{5}$ differs from both $u,v$. Similarly, $(7,8,6)$ and $(7,8,9)$ show that $\dissenter{7}{8}$ differs from both. Thus $\dissenter{7}{8}=\dissenter{7}{5}=\beta$. Comparing $(7,8,9)$ and $(1,8,9)$ gives $\dissenter{1}{8}=\dissenter{7}{8}=\beta$. The triangle $(2,1,8)$ now has two edges with the same dissenting voter, contradicting the triangle property.
\end{proof}

For this tournament, the union of the supports of three-voter SRB contains $9$ (by the first ballot in our example) and excludes $0$. As $0\to9$, this union does not satisfy \Cref{ax:behavioral-collective-exclusion}. Thus the variation in electorate size in \eqref{eq:collectively-possible} is consequential even for SRB. We make no claim of minimality.

\section{Further properties of Smith Random Ballot}
\label{app:positive-proofs}

We retain the domain of \Cref{sec:properties}. The Smith set is the strongly connected component which defeats every other component of the majority tournament \cite[\S3.3.3]{BrandtEtAl2016}. We prove the remaining assertions of \Cref{prop:properties} concerning changes to the ballots and the agenda.

\begin{proposition}\label{prop:candidate-monotonicity}
If one voter raises candidate $x$ without changing the relative order of any other candidates, the winning probability of $x$ cannot decrease.
\end{proposition}

\begin{proof}
Let $R,R'$ be the original and altered profiles, with Smith sets $S,S'$, respectively. If $x\notin S$, then $\SRB{A}{R}(x)=0$ and there is nothing to prove. We may therefore suppose $x\in S$.

Only majority comparisons involving $x$ can change, and none can change against her. Hence $S$ still defeats every outsider, so $S'\subseteq S$. Can we lose $x$ from the Smith set by raising her? If $x\notin S'$, then every member of $S'$ defeats $x$ at $R'$, and therefore did so at $R$. All other comparisons between members of $S'$ and their opponents outside $S'$ are unchanged. Thus $S'$ was already dominant at $R$, so $S\subseteq S'$, a contradiction.

We have shown that $x\in S'\subseteq S$. Every voter who ranked $x$ highest in $S$ still ranks her highest in $S'$, including the voter who raised her. Thus $\SRB{A}{R'}(x)\ge \SRB{A}{R}(x)$. We may likewise raise $x$ on several ballots, one at a time.
\end{proof}

\begin{proposition}\label{prop:smith-outsider-independence}
Removing a candidate outside the Smith set preserves every remaining candidate's winning probability. The same holds when a new candidate is added who is defeated by every member of the original Smith set.
\end{proposition}

\begin{proof}
In either case the original Smith set remains strongly connected and dominant, and is therefore still the Smith set. Every ballot selects the same candidate as before.
\end{proof}

In \Cref{ax:behavioral-clone-contraction}, we considered two clones whom every voter ranks in the same order. We now replace a candidate $c$ by a nonempty block $C$ of clones. On each ballot the clones occupy consecutive positions in place of $c$, but the voters need not agree on their order.

\begin{proposition}\label{prop:clone-consistency}
The winning probability of every original candidate other than $c$ is unchanged, and the sum of the probabilities of the clones in $C$ equals the original probability of $c$.
\end{proposition}

\begin{proof}
Let $R,R'$ be the profiles before and after cloning, and $S,S'$ their respective Smith sets. Every clone inherits the majority comparisons of $c$ against the candidates outside the block, and the comparisons among those candidates are unchanged.

If $c\notin S$, then $S$ remains strongly connected and dominant, so $S'=S$. If $S=\set{c}$, then $C$ is dominant and $S'=\Smith{C}{\restrictto{R'}{C}}$.

Suppose instead that $c\in S$ and $\card{S}>1$. For each $s\in S\setminus\set{c}$ there are simple directed paths from $c$ to $s$ and from $s$ to $c$ within $S$. We can replace $c$ by any clone on these paths, so every clone is mutually reachable with every member of $S\setminus\set{c}$. Hence $(S\setminus\set{c})\cup C$ is strongly connected. It also defeats every outsider, so it is precisely $S'$.

In all three cases, the Smith candidates outside the block are just $S\setminus\set{c}$, and at least one clone belongs to $S'$ if and only if $c\in S$. A ballot which formerly selected a candidate other than $c$ still selects her, since either no clone is eligible or that ballot ranks her above the entire block. A ballot which formerly selected $c$ now selects its favorite clone in $S'$. Thus each candidate outside the block retains her probability, and the clones collectively inherit that of $c$.
\end{proof}

We have determined the chance that one of the clones is elected. Composition consistency would have us divide this probability by holding a separate election on the ballots restricted to the clones \cite[\S3]{BrandlBrandtSeedig2016}. Under our rule, however, a voter's preference among the clones need not have any bearing on the outcome if she prefers a Smith candidate outside the block to every clone.

\begin{example}
\label{ex:cloning-composition}
We consider three ballots $abc$, $bca$, and $cab$. Each candidate belongs to the Smith set and receives probability $1/3$. We replace $b$ by two clones $b_1,b_2$, as follows.
\[
 \begin{array}[b]{c|l}
 \text{Voter} & \text{Ranking}\\\hline
 1 & a \succ b_1 \succ b_2 \succ c\\
 2 & b_2 \succ b_1 \succ c \succ a\\
 3 & c \succ a \succ b_1 \succ b_2
 \end{array}
\]
By the proof of \Cref{prop:clone-consistency}, all four candidates belong to the Smith set. The first and third voters still select $a$ and $c$, respectively, while the second selects $b_2$. Thus $a,b_2,c$ each receive probability $1/3$ and $b_1$ receives zero.

If we hold a separate election among the clones, however, $b_1$ defeats $b_2$ by two votes to one. Composition consistency would therefore give $b_1$ the whole of the block's probability, rather than $b_2$.
\end{example}

\end{document}